\documentclass[11pt]{article}
\usepackage[margin=1in]{geometry}
\usepackage[T1]{fontenc}
\usepackage{lmodern,amsmath,amssymb,amsthm,mathtools,microtype}
\usepackage[numbers]{natbib}
\usepackage[hidelinks]{hyperref}
\usepackage{enumitem,needspace}
\usepackage{longtable,array}
\usepackage{xcolor}
\usepackage{tikz}
\usetikzlibrary{arrows.meta}
\usepackage{placeins}
\setlist{nosep}

\newtheorem{theorem}{Theorem}[section]
\newtheorem{proposition}[theorem]{Proposition}
\newtheorem{lemma}[theorem]{Lemma}
\newtheorem{corollary}[theorem]{Corollary}
\theoremstyle{definition}
\newtheorem{defn}[theorem]{Definition}
\newtheorem*{defnstar}{Definition}
\theoremstyle{remark}
\newtheorem{remark}[theorem]{Remark}

\newcommand{\EE}{\mathbb E}
\newcommand{\PP}{\mathbb P}
\newcommand{\Var}{\operatorname{Var}}
\newcommand{\Law}{\mathcal L}
\newcommand{\TV}{\mathrm{TV}}
\newcommand{\one}{\mathbf 1}

\newcommand{\LambdaN}{\Lambda_n}
\newcommand{\wscale}{\Delta}

\title{Cutoff and a limit shape for the $d$-dimensional North-East\\
model in the open ergodic regime}
\author{Na Lin \and Aaron Smith}
\date{}

\begin{document}
\maketitle

\begin{abstract}
The North-East model, introduced in \citet{ReiterMauchJackle1992}, is an oriented kinetically constrained model (KCM) in which every site $x$ has a spin in $\{0,1\}$, and a site may update its spin only when both its south and west neighbours have spin zero. In this paper, we consider this process and its natural analogues in all dimensions $d \geq 2$. \citet{Chleboun2026} established linear-time \textit{pre}-cutoff for oriented KCMs under a uniform spectral-gap condition. For the North-East model on the finite cube $\LambdaN = \{1,\ldots,n\}^d$ with exterior spins fixed at zero, we establish total-variation cutoff with window $O(\sqrt{n\log(n+1)})$ for every fixed $d\ge2$ and all occupancy rates in the open ergodic regime. Our approach analyzes a corner passage time $T_{n}$ using a standard Doob martingale argument and a more delicate geometric construction. Early work on the North-East model conjectured that the full ``front'' of sites that have ever had spin 0 also has a limiting speed and shape \cite{KordzakhiaLalley2006}, a conjecture that is closely related to cutoff. We prove this conjecture and its $d$-dimensional analogue for the North-East model on the positive orthant \(\Lambda_\infty=\{1,2,\ldots\}^d\) started from all ones with an evolving equilibrium exterior, again for all occupancies in the open ergodic regime.
\end{abstract}

\section{Introduction}

Kinetically constrained models (KCMs) were introduced as stochastic models of slow relaxation in glassy systems; see \textit{e.g.} \citet{FredricksonAndersen1984} and 
\citet{PalmerSteinAbrahamsAnderson1984} for two early examples. Many commonly-studied KCMs, including the North-East model, are Markov chains with extremely simple stationary measures but complicated dynamics introduced by the constraints. Slightly more precisely, they are Markov processes on $\{0,1\}^{V}$ for a set of sites $V$ that evolves as follows. Each site independently attempts, at rate one, to replace its spin by a Bernoulli$(1-q)$ variable; the replacement only occurs when certain constraints on the spins of nearby sites are satisfied. For the North-East process on the cube, $V = \LambdaN \equiv \{1,\ldots,n\}^d$, and the constraint is that all $d$ neighbours in the negative coordinate
directions have spin zero \cite{ChlebounMartinelli2013}. 
Physically, these constraints in KCMs represent dynamic facilitation or caging.  
At low facilitating density, this mechanism produces slow and
spatially heterogeneous relaxation, cooperative rearrangements, and in some models blocked configurations or an ergodicity-breaking transition
\cite{RitortSollich2003,KordzakhiaLalley2006,CancriniMartinelliRobertoToninelli2008}.

The North-East model is an example of an \textit{oriented} KCM, meaning that the constraint set associated with a point $x$ lies entirely within an open half-space bounded by a hyperplane passing through $x$, with the half-spaces chosen in the same direction for all $x$. The simplest oriented KCM is the one-dimensional East model, which  was introduced by \citet{JackleEisinger1991}.  Broader classes of constraints, including the North-East model, were introduced in \citet{ReiterMauchJackle1992}. 
For a general introduction to the
physical motivation, the main examples, and the relation with glassy dynamics,
see \cite{RitortSollich2003,HartarskyToninelliBook2025}.

The first rigorous results on the mixing properties of the East and North-East models concentrated on ergodicity and relaxation of the models on infinite lattices at
equilibrium.  For the East model, \citet{AldousDiaconis2002} proved positivity
of the spectral gap.
For the North-East model, \citet{KordzakhiaLalley2006} proved an ergodicity transition: the model is ergodic for $q$ above a threshold determined by oriented percolation and non-ergodic for $q$ below this threshold. They also proved mixing in the ergodic regime.  \citet{CancriniMartinelliRobertoToninelli2008} developed a
general connection between bootstrap percolation and spectral gap of KCMs, and they proved positivity of the
spectral gap throughout the ergodic region for a broad class of KCMs, including
the North-East model.

Subsequent work obtained finite-volume and out-of-equilibrium estimates for
several oriented KCMs.  \citet{ChlebounMartinelli2013} proved an
$O(n\log n)$ mixing-time bound for oriented KCMs whenever the relaxation time
is bounded. For all KCMs in a class of East-like processes, \citet{ChlebounFaggionatoMartinelli2015} proved an $O(n)$ mixing-time bound 
and also proved a local convergence estimate. While it has been conjectured that many KCMs exhibit cutoff, this has been proved for
relatively few KCMs: examples include the one-dimensional East process
\cite{GangulyLubetzkyMartinelli2015}, the one-dimensional FA-1f process
\cite{Ertul2022}, the square plaquette model \cite{ChlebounSmith2019},
and multidimensional East models in particular parameter and boundary regimes
\cite{CouzinieMartinelli2022,CampaillaMartinelli2025}. 
The recent paper \citet{HartarskyToninelli2024} made substantial progress towards proving cutoff-like results, proving
exponential convergence in infinite volume and linear-time pre-cutoff in a perturbative regime where the facilitating density $q$ is close to one.  \citet{Chleboun2026} proved linear-time pre-cutoff for every oriented
update family throughout its open ergodic regime.

Our cutoff result strengthens the result of
\citet{Chleboun2026} for the $d$-dimensional North-East process. Theorem~\ref{thm:main} proves cutoff at time
$\Theta(n)$ and with window $O_{q}\!\left(\sqrt{n\log(n+1)}\right)$ for every fixed $q$ in the open ergodic regime. 

The question of cutoff is closely related to the question of ``shape theorems.'' For the North-East model, \citet[Section~5, Conjecture~1]{KordzakhiaLalley2006} asked whether the sites that have ever
been zero in an initially blocked quadrant have a deterministic limit shape when the exterior starts in equilibrium. Theorem~\ref{thm:shape} proves their conjecture and its higher-dimensional analogue for every $q$ in the open ergodic regime, with no rate. In a companion manuscript \cite{CompanionShape2026}, we obtain
$n^{1/2+\varepsilon}$-scale concentration of the front for every $\varepsilon>0$, but only in the perturbative regime where $q$ is sufficiently close to one.

\subsection{Basic notation and statements of main results}\label{sec:basic-definitions}

Since this paper involves many processes with similar definitions, we keep a list of our main pieces of notation in Appendix~\ref{app:notation} for ease of reference.

Fix an integer $d\ge2$ and $q\in(0,1)$, and write $p=1-q$.
Let $q_c$ be the infinite-volume ergodicity threshold for the North-East
model. In our convention, $q_c=1-p_c$, where
$p_c$ is the critical open-site probability for oriented site percolation on $\mathbb Z^d$
\cite{Schonmann1992,KordzakhiaLalley2006,CancriniMartinelliRobertoToninelli2008}.
We call the interval $q_c<q<1$ the \emph{open ergodic regime}, and will only consider $q$ in this interval.

Let $e_1,\ldots,e_d$ be the standard coordinate vectors in $\mathbb Z^d$
and put $\mathcal P=\{e_1,\ldots,e_d\}$.
For $n \in \mathbb{N}$, set $\LambdaN=\{1,\ldots,n\}^d$ and
$\Omega_n=\{0,1\}^{\LambdaN}$.
We call the elements of $\LambdaN$ \emph{sites} and the elements of
$\Omega_n$ \emph{configurations}.  For $\eta\in\Omega_n$ and
$x\in\LambdaN$, call $\eta_x$ the \emph{spin at $x$}.
For $\eta\in\Omega_n$, define its \emph{extension} to $\mathbb Z^d$ by
$\eta_x=0$ for $x\notin\LambdaN$, and use the same symbol $\eta$ for the
configuration and its extension. For $x\in\mathbb Z^d$, define the set of
\emph{predecessors of $x$} by
\[
  \mathcal N(x)=\{x-e:e\in\mathcal P\}.
\]

We use the following graphical definition of the North-East process.\footnote{We allow both finite and infinite active sets. The following definitions pose no problems for finite active sets, and for finite boxes with exterior spins fixed at zero we use basic properties such as existence and uniqueness of the stationary measure without comment. As noted in \cite[Section~2.2]{ChlebounMartinelli2013}, the graphical construction extends to infinite active sets by a standard percolation argument.}

\Needspace{7\baselineskip}
\begin{defn}[$d$-dimensional North-East process]\label{def:north-east}
Fix $\Lambda\subset\mathbb Z^d$, an exterior configuration
$\omega\in\{0,1\}^{\Lambda^c}$, and an initial configuration
$\xi\in\{0,1\}^\Lambda$. We call $\Lambda$ the \emph{active set}. At each $x\in\Lambda$, take an independent rate-one Poisson clock and
write $\mathcal T_x$ for its set of ring times. Give each ring
$t\in\mathcal T_x$ a mark $\beta_x(t)\in\{0,1\}$ with
\[
  \PP(\beta_x(t)=0)=q,
  \qquad
  \PP(\beta_x(t)=1)=p.
\]
Take all marks independently of one another and of the clocks. We call
$(\mathcal T_x,\beta_x)$ the \emph{marked Poisson process} at $x$.

Define the \emph{spin path} $(\eta(t))_{t\ge0}$ as follows. Set
$\eta_x(0)=\xi_x$ for $x\in\Lambda$ and $\eta_x(t)=\omega_x$ for
$x\notin\Lambda$ and $t\ge0$.
For $x\in\Lambda$, a ring $t\in\mathcal T_x$ is called
\emph{legal} if
\[
  \eta_y(t-)=0\qquad\text{for every }y\in\mathcal N(x).
\]
At a legal ring at $x$, set $\eta_x(t)=\beta_x(t)$. Keep $\eta_x$
constant between its legal rings.

We define the \emph{North-East process} $\eta$ to consist
of the spin path together with the marked Poisson processes
$(\mathcal T_x,\beta_x)_{x\in\Lambda}$, which we call its
\emph{driving randomness}.
When we need to consider several copies of the North-East process together, we use superscripts to distinguish the copies of the driving randomness by writing
$(\mathcal T_x^\eta,\beta_x^\eta)_{x\in\Lambda}$
for the driving randomness associated with $\eta$.
\end{defn}

For a set $\Lambda \subset \mathbb{Z}^{d}$, define
$\pi_\Lambda=\operatorname{Ber}(p)^{\otimes\Lambda}$ and write
$\pi_n=\pi_{\LambdaN}$.
Note that $\pi_\Lambda$ is invariant for any North-East process with active set $\Lambda$. We use the shorthand $\pi= \pi_{\mathbb Z^d}$. Call a North-East process on $\Lambda$
\emph{stationary} if its initial configuration has law $\pi_\Lambda$.

We use the following notation for the two settings considered in this paper.
In Sections~\ref{sec:mixing}--\ref{sec:martingale}, we study cutoff for the North-East
process on the finite cube $\Lambda_n$, while in
Sections~\ref{sec:rectangles}--\ref{sec:uniform}, we study the limiting shape for the
North-East process on the positive orthant
$\Lambda_\infty=\{1,2,\ldots\}^d$.
In either setting, we write $\mathbf{1}$ for the
all-one configuration on the corresponding set of sites.

For the cutoff problem, unless otherwise stated, we take $\Lambda=\LambdaN$ and $\omega\equiv0$.
For $\xi\in\Omega_n$, let $\eta^\xi$ be the North-East process on
$\LambdaN$ started from $\xi$ with exterior configuration set identically to 0. In particular,
$\eta^{\one}$ starts from all ones on $\LambdaN$.

For the shape problem, set
$\Lambda_\infty^c=\mathbb Z^d\setminus\Lambda_\infty$.
For $\xi\in\{0,1\}^{\Lambda_\infty}$, let
$\eta^{{\rm e},\xi}$ be the North-East process with active set
$\mathbb Z^d$, whose initial spins equal $\xi$ on
$\Lambda_\infty$ and are independent Bernoulli$(p)$ spins on
$\Lambda_\infty^c$, independently of the driving randomness.
In particular, $\eta^{{\rm e},\one}$ starts from all ones on
$\Lambda_\infty$ and from equilibrium on $\Lambda_\infty^c$.

We first consider the finite-volume process.
For $x\in\LambdaN$, define the \emph{passage time} $H_x$ to be the first legal-ring time at $x$ in $\eta^{\one}$:
\begin{equation}\label{eq:def-H}
  H_x
  =
  \inf\bigl\{t\in\mathcal T_x^{\eta^{\one}}:
    \eta^{\one}_y(t-)=0\text{ for every }y\in\mathcal N(x)\bigr\},
\end{equation}
setting $H_z=0$ for $z\notin\LambdaN$ and using the convention
$\inf\varnothing=\infty$. Write $T_n$ for the passage
time to the upper corner, so that $T_n=H_{(n,\ldots,n)}$.

We now give some general notation. For a random variable $X$, write $\Law(X)$ for its law.
For probability measures $\mu$ and $\nu$ on $\Omega_n$, write
$\|\mu-\nu\|_{\TV}=\max_{E\subseteq\Omega_n}|\mu(E)-\nu(E)|$ for their
total-variation distance. Set
\[
  d_n(t)
  =
  \max_{\xi\in\Omega_n}
  \bigl\|\Law(\eta^\xi(t))-\pi_n\bigr\|_{\TV},
  \qquad
  t_{\mathrm{mix}}^{(n)}(\varepsilon)
  =
  \inf\{t\ge0:d_n(t)\le\varepsilon\}.
\]
We say that a sequence of Markov processes indexed by $n$ exhibits
\emph{cutoff} if there exists a sequence $(a_n)$ satisfying $a_n\to\infty$ and
\[
  \frac{t_{\mathrm{mix}}^{(n)}(\varepsilon)}{a_n}\longrightarrow1
  \qquad
  \text{for every }\varepsilon\in(0,1).
\]

Our first main result establishes cutoff for the
North-East process on $\Lambda_n$:

\begin{theorem}\label{thm:main}
For every fixed $q\in(q_c,1)$ there are constants $c_q,C_q\in(0,\infty)$
such that, for all $n\ge2$,
\begin{align}
 \Var(T_n)&\le C_q n\log(n+1),\label{eq:main-concentration}\\
 c_q n&\le\EE T_n\le C_q n.\nonumber
\end{align}
Moreover, for every fixed $\varepsilon\in(0,1)$,
\begin{equation}\label{eq:main-mixing}
 t_{\mathrm{mix}}^{(n)}(\varepsilon)=\EE T_n+
 O_{q,\varepsilon}\!\left(\sqrt{n\log(n+1)}\right).
\end{equation}
In particular, the sequence exhibits cutoff.
\end{theorem}
\begin{proof}
See Section~\ref{sec:rect-proof}.
\end{proof}

We next introduce notation related to passage times for the
orthant process $\eta^{{\rm e},\one}$.

\begin{defn}\label{def:quadrant}
For $x\in\Lambda_\infty$, define the \emph{passage time}
$H_x^{\rm e}$ to be the first legal-ring time at $x$
in $\eta^{{\rm e},\one}$:
\begin{equation*}
 H_x^{\rm e}
 =
 \inf\bigl\{t\in\mathcal T_x^{\eta^{{\rm e},\one}}:
 \eta^{{\rm e},\one}_y(t-)=0\text{ for every }y\in\mathcal N(x)\bigr\},
\end{equation*}
setting $H_z^{\rm e}=0$ for $z\notin\Lambda_{\infty}$ and using the convention
$\inf\varnothing=\infty$.
Also define the first-zero time
\[
 J_x=\inf\{t\ge0:\eta_x^{{\rm e},\one}(t)=0\}.
\]
For $t\ge0$, define
\[
 \mathcal I_t=\{x\in \Lambda_\infty:H_x^{\rm e}\le t\},\qquad
 \mathcal R_t=\{x\in \Lambda_\infty:J_x\le t\}.
\]
Write $b(x)=\EE H_x^{\rm e}$.
\end{defn}

For $u\in\mathbb R^d$, write
$\|u\|_1=\sum_{i=1}^d|u_i|$ and
$\|u\|_\infty=\max_{1\le i\le d}|u_i|$.
For nonempty sets $A,B\subseteq\mathbb R^d$,
we define the Hausdorff distance in the sup norm by
\[
 d_{\rm H}(A,B)=\max\left\{
 \sup_{u\in A}\inf_{w\in B}\|u-w\|_\infty,\,
 \sup_{w\in B}\inf_{u\in A}\|u-w\|_\infty
 \right\},
\]
with $d_{\rm H}(\varnothing,\varnothing)=0$ and value $\infty$ when exactly one of the two sets is empty. 
Write $[d]=\{1,\ldots,d\}$. For each nonempty $I\subseteq[d]$,
define
\[
 F_I=\{u\in[0,\infty)^d:u_i>0\text{ if and only if }i\in I\}.
\]
Note that the ``if and only if'' in the definition
ensures that $F_I$ excludes the relative boundary of the
corresponding coordinate face.
For $u\in[0,\infty)^d$, define $\lfloor u\rfloor_1\in\Lambda_\infty$ by
\[
 (\lfloor u\rfloor_1)_i=\max\{1,\lfloor u_i\rfloor\},\qquad i\in[d].
\]
In particular, if $u\in F_I$, then $(\lfloor tu\rfloor_1)_i=1$ for every
$i\notin I$ and $t\ge0$.

Our second main result concerns the North-East process on $\Lambda_\infty$.
For $d=2$, it proves the conjecture of
\citet[Section~5, Conjecture~1]{KordzakhiaLalley2006}.

\begin{theorem}\label{thm:shape}
For every $q\in(q_c,1)$, there exist $C_q\in(0,\infty)$ and a function
$g_q:[0,\infty)^d\to[0,\infty)$ with the following properties.
The function $g_q$ is coordinatewise nondecreasing, concave
and positively homogeneous of degree one, and satisfies
\begin{equation}\label{eq:g_symmetry}
 g_q(u_1,\ldots,u_d)=g_q(u_{\rho(1)},\ldots,u_{\rho(d)})
\end{equation}
for every $u\in[0,\infty)^d$ and every permutation $\rho$ of $[d]$.
For every $u\in[0,\infty)^d$,
\begin{equation}\label{eq:glinear}
 \|u\|_1\le g_q(u)\le C_q\|u\|_1.
\end{equation}
Moreover, the restriction of $g_q$ to each $F_I$ is continuous.

Almost surely, for every nonempty $I\subseteq[d]$ and every
compact $K\subset F_I$,
\[
 \sup_{u\in K}\left|t^{-1}H_{\lfloor tu\rfloor_1}^{\rm e}-g_q(u)\right|
 \longrightarrow0
 \qquad\text{as }t\to\infty,\ t\in\mathbb R.
\]
Moreover, for every $u\in[0,\infty)^d$,
\[
 n^{-1}{H_{\lfloor nu\rfloor_1}^{\rm e}}\longrightarrow g_q(u)
 \qquad\text{in }L^1.
\]

Define
\begin{equation}\label{eq:Sdef}
 \mathcal S_q=\overline{\{u\in[0,\infty)^d:g_q(u)<1\}},
\end{equation}
where the closure is taken in $\mathbb R^d$. Then $\mathcal S_q$ is compact
and has nonempty interior, and
\begin{equation}\label{eq:shape-main}
 d_{\rm H}(t^{-1}\mathcal I_t,\mathcal S_q)\longrightarrow0,
 \qquad d_{\rm H}(t^{-1}\mathcal R_t,\mathcal S_q)\longrightarrow0
 \quad\text{almost surely as }t\to\infty.
\end{equation}
\end{theorem}
\begin{proof}
See Section~\ref{sec:uniform}.
\end{proof}

Our result also immediately implies that the region immediately behind the front is ``close to equilibrium'' in some sense. See Corollary~\ref{cor:qual-relaxation} for a precise statement.

\begin{remark}[Why does this prove the conjecture in
\cite{KordzakhiaLalley2006}]
The conjecture of \citet[Section~5, Conjecture~1]
{KordzakhiaLalley2006} concerns the case $d=2$ and is stated using a slightly different
notation. Their facilitating spin $1$ corresponds to our spin $0$,
and their parameter $p$ corresponds to our parameter $q$.
Under this relabelling, their initially blocked quadrant and evolving
equilibrium exterior agree with our setup, and their set of sites that
have flipped at least once is $\mathcal R_t$.
For a set $A\subseteq\mathbb Z^2$, they denote by
$\widehat A$ the union of all unit squares centered at points
of $A$, that is,
\[
 \widehat A
 =\bigcup_{x\in A}
 \left(x+\left[-\frac12,\frac12\right]^2\right).
\]
We note that, since $A\subseteq\widehat A$ and every point of
$\widehat A$ lies within sup-norm distance $1/2$ of a site
in $A$, we have $d_{\rm H}(A,\widehat A)\le 1/2$.
By the triangle inequality and Theorem~\ref{thm:shape},
\[
\begin{aligned}
 d_{\rm H}(t^{-1}\widehat{\mathcal R_t},\mathcal S_q)
 &\le t^{-1}d_{\rm H}(\widehat{\mathcal R_t},\mathcal R_t)
       +d_{\rm H}(t^{-1}\mathcal R_t,\mathcal S_q)\\
 &\le \frac{1}{2t}
       +d_{\rm H}(t^{-1}\mathcal R_t,\mathcal S_q)
 \longrightarrow 0 \qquad \text{almost surely as $t\to\infty$.}
\end{aligned}
\]
Thus Theorem~\ref{thm:shape} almost immediately implies the conjecture.
\end{remark}

\subsection{Related work}

The term cutoff was introduced by \citet{AldousDiaconis1986} in their study
of card shuffling, and the existence or non-existence of cutoff is now also
viewed as an important property of Markov chains in statistical physics;
see \cite{Diaconis1996,LevinPeresWilmer2009} for background.

As discussed in the introduction, there has been a long line of work on
ergodicity and convergence to equilibrium for the North-East process and
other oriented KCMs. This includes ergodicity and mixing for the North-East
process \cite{KordzakhiaLalley2006} and positive spectral gaps for the East
and North-East models
\cite{AldousDiaconis2002,CancriniMartinelliRobertoToninelli2008}. With 
facilitating boundary conditions, there are also $O(n\log n)$ mixing-time bounds for
oriented KCMs with a uniformly positive spectral gap
\cite{ChlebounMartinelli2013}, linear-time bounds for East-like
models \cite{ChlebounFaggionatoMartinelli2015}, and linear-time pre-cutoff
for broad classes of KCMs at high facilitating density \cite{HartarskyToninelli2024}
and for oriented KCMs throughout the open ergodic regime
\cite{Chleboun2026}. There have also been several papers proving cutoff for KCMs, including \cite{GangulyLubetzkyMartinelli2015,Ertul2022,CouzinieMartinelli2022,CampaillaMartinelli2025}.

Our cutoff proof uses several important estimates and ideas from this literature. The most important general result we need is the existence of a positive spectral gap throughout the open ergodic regime. For $d=2$, this was proved by
\citet[Theorem~6.15]{CancriniMartinelliRobertoToninelli2008}, and for general $d\ge2$, it follows from \citet[Corollary~1.8]{Hartarsky2022}. We also use many problem-specific estimates and constructions from the very recent paper \cite{Chleboun2026}. In particular, the proof of
Proposition~\ref{prop:passage-coupling} closely follows the coupling induction
in \cite[Lemma~3.4]{Chleboun2026} and the proof of Lemma~\ref{lem:fill} is based on an adaptation of the
backward construction in \cite[Lemma~3.5]{Chleboun2026}.

There is a long history of proving shape theorems for spatial growth models, going back to \citet{Richardson1973}. Based on this, the conjecture of \citet[Section~5, Conjecture~1]{KordzakhiaLalley2006} that the North-East process has a limit shape was natural. Several similar shape theorems have been proved for simpler KCMs. The most directly relevant is the shape theorem of \citet{Blondel2013} for the one-dimensional East model, which takes the form of a law of large numbers for the position of the front.

Shape theorems and front-speed estimates can be used to establish cutoff when the time
needed to cross a box is concentrated and relaxation behind the front is
sufficiently fast; see \cite[Section~4]{HartarskyToninelli2024}.
\citet{GangulyLubetzkyMartinelli2015} used a front central limit theorem
to prove cutoff for the one-dimensional East model, and \citet{Ertul2022} used front
fluctuation and relaxation estimates to prove cutoff for the one-dimensional
FA-1f model at high facilitating density. With minimal boundary conditions,
\citet{CouzinieMartinelli2022} proved cutoff for multidimensional East
models at low facilitating density using front-speed bounds that show
slower propagation along the coordinate axes than through the interior; this argument does not require a full shape theorem. \citet{CampaillaMartinelli2025} proved cutoff for the same boundary
conditions at high facilitating density under assumptions on
oriented-percolation thresholds.

We mention some results that we rely on in this paper that are standard in probability theory but are not (to our knowledge) heavily used in previous work on cutoff and shape theorems for KCMs. The main estimates in this paper eventually reduce to bounding the increments of a certain Doob martingale. Related martingale arguments appear in first-passage percolation \cite{Zhang2010}, where concentration of passage times is also a central problem. We view the estimates in
\citet[Section~3]{ArmstrongCardaliaguet2018} as particularly similar - both rely on using deterministic approximations of growing random sets to estimate martingale increments. Finally, we note that we have found the nearly-subadditive version of Fekete's theorem in \citet{FurediRuzsa2020} to be extremely useful for organizing the argument. A well-known difficulty of KCMs is that they have far weaker monotonicity properties than \textit{e.g.} the Ising model - for example, changing some initial spins from one to zero need not increase the probability that a specified site is zero at a later time. We use \cite[Theorem~3]{FurediRuzsa2020} to deal with small defects in subadditivity relationships that might otherwise follow from monotonicity.

\section{Further notation and proof sketch}\label{sec:rect}

We give further notation that is needed for the proof sketch. This notation \textit{is} used throughout the paper, not merely in this section.

\subsection{Basic notation and conventions}\label{sec:basic-conventions}
Fix $q_c<q<1$ throughout the paper. During proofs, constants $c_q,C_q>0$
may change between occurrences but always depend only on $q$ and the fixed dimension $d$.
Similarly, when we use expressions such as $\lfloor tu \rfloor$ and $\lfloor tu\rfloor_1$ to round rescaled direction vectors $u \in (0,\infty)^d$, the associated bounds should be understood to hold only for $t$ sufficiently large. These conventions allow us to significantly reduce the number of special cases and pieces of notation.

For a random variable $X$, write $\|X\|_u=(\EE|X|^u)^{1/u}$
for $u\ge1$. For $x,y \in \mathbb{R}$, write $x_+=\max\{x,0\}$ and $x\wedge y=\min\{x,y\}$.

We write $\vec{0}=(0,\ldots,0)$ and $\vec{1}=(1,\ldots,1)$
for the origin and the lower corner of $\Lambda_n$, respectively.
For $x,y\in\mathbb R^d$, write $x\preceq y$ when $x_i\le y_i$ for $i\in[d]$.
For sites $z\preceq z'$, call $R=[z,z']=\{x\in\mathbb Z^d:z\preceq x\preceq z'\}$
the \emph{box} with lower corner $z$ and upper corner $z'$.
Call $A\subseteq R$ a \emph{lower set} if $y\in A$ whenever $x\in A$,
$y\in R$ and $y\preceq x$.

For a lower set $A\subseteq R$ and integers $k\ge0$, define
\begin{equation}\label{def:expand}
 U(A)=A\cup\{x\in R:\mathcal N(x)\cap R\subseteq A\}.
\end{equation}
We let $U^0(A)=A$ and $U^{k+1}(A)=U(U^k(A)), k\ge0$.

For $x\in\mathbb Z^d$, define its \emph{height}
by $h(x)=\sum_{i=1}^d(x_i-1)$. For $E\subseteq\mathbb Z^d$, call a finite sequence $(x_1,\ldots,x_k)$
of sites in $E$ a \emph{directed path in $E$} if $k\ge1$ and whenever $k\geq 2$,
$x_{i+1}-x_i\in\mathcal P$ for $1\le i<k$. Define the \emph{length} of such a path
to be the number $k$ of sites.

\subsection{Passage times and other important constructions}\label{sec:passage-constructions}

For any North-East process $\sigma$, active site $x$, and $s\ge0$,
let $\ell_x^\sigma(s)$ denote the first legal-ring time at $x$ strictly after $s$:
\begin{equation}\label{eq:def-ell}
  \ell_x^\sigma(s)=\inf\{t>s:t\in\mathcal T_x^\sigma,\
             \sigma_y(t-)=0\text{ for every }y\in\mathcal N(x)\}.
\end{equation}
Set $\ell_x^\sigma(\infty)=\infty$.

\begin{defn}[Same-noise coupling]
\label{def:same-noise}
Let $\eta$ and $\eta'$ be North-East processes with active sets $\Lambda$
and $\Lambda'$. For $E\subseteq \Lambda\cap \Lambda'$ and a time interval
$\mathcal J\subseteq[0,\infty)$, call the coupling a \emph{same-noise coupling on
$E\times\mathcal J$} if the marked Poisson processes of $\eta$ and $\eta'$ agree
at every site of $E$ during $\mathcal J$.
\end{defn}
When $\Lambda=\Lambda'=E$ and $\mathcal J=[0,\infty)$, we simply call this a
\emph{same-noise coupling}.

\begin{defn}[Box passage time]\label{def:rect}
Let $R=[z,z']$ be a lattice box with side lengths
$a_i=z'_i-z_i+1$, $i\in[d]$, and put $D=\sum_{i=1}^d a_i$.
Define its predecessor boundary by
\[
 \partial_-R=\{y\notin R:y+e_i\in R\text{ for some }i\in[d]\}.
\]
For a North-East process $\sigma$ whose active set contains $R$,
set $t_y=0$ for all $y\in\partial_-R$
and define recursively, in increasing order of height $h(x)$,
\begin{equation}\label{eq:rect-recursion}
 t_x=\ell_x^{\sigma}\!\left(
 \max_{y\in\mathcal N(x)}t_y\right),
 \qquad x\in R.
\end{equation}
More generally, for any $u\ge0$, use the recursion \eqref{eq:rect-recursion} with $t_y=u$ for $y\in\partial_-R$, and define $B_R^\sigma(u)=t_{z'}$. 

Let $\sigma^\Lambda$ be a stationary North-East process
on a finite box $\Lambda$ containing $R$, with
all exterior spins fixed at zero.
Define the \emph{finite-volume box passage time}
by $T_R^\Lambda=B_R^{\sigma^\Lambda}(0)$.

Let $\sigma^{\rm e}$ be a stationary North-East
process on $\mathbb Z^d$, which we
call the stationary full-lattice process. Define the
\emph{full-lattice box passage time} by
$T_R^{\rm e}=B_R^{\sigma^{\rm e}}(0)$.
\end{defn}

We briefly remark on some properties of $T_{\LambdaN}^{\LambdaN}$ that are important for understanding the proof sketch, but which are proved later. When $R=\Lambda=\LambdaN$, Proposition~\ref{prop:passage-coupling}
shows that the first legal-ring times $H_x$ in the all-one process obey \eqref{eq:rect-recursion} under the same-noise coupling of $\eta^{\one}$ and $\sigma^{\LambdaN}$.
Induction in height therefore gives $t_x=H_x$ for all $x\in\LambdaN$, and hence, under this coupling,
\begin{equation}\label{eq:square-passage-identification}
 T_{\LambdaN}^{\LambdaN}=T_n.
\end{equation}

Theorem~\ref{thm:main} will then follow almost immediately from the following bound on the variance of $T_{\LambdaN}^{\LambdaN}$.\footnote{We deliberately prove a more general variance bound than is needed for the cutoff theorem. The extra generality doesn't take up a substantial amount of space, and is needed for the shape theorem below and in our companion paper \cite{CompanionShape2026}.}
For $D\ge2$, let
\begin{equation}\label{eq:fluctuation-scale}
 \wscale(D)=\sqrt{D\log(D+1)}.
\end{equation}

\begin{theorem}[Concentration of box passage times]\label{thm:rect}
For each fixed $q_c<q<1$ there is $C_q<\infty$ such that for every finite cube $\Lambda$ with frozen configuration identically zero and every box
$R\subseteq\Lambda$ with $D$ as in Definition~\ref{def:rect},
\begin{equation}\label{eq:rect-variance}
 \Var(T_R^\Lambda)\le C_q \, \wscale(D)^2.
\end{equation}
The same bound holds for $\Var(T_R^{\rm e})$. There are also constants
$\tau_q,c_q>0$, depending only on $d$ and $q$, such that
\begin{equation}\label{eq:full-lattice-tail}
 \PP(T_R^{\rm e}>\tau_qD+u)\le C_q e^{-c_qu},\qquad u\ge0.
\end{equation}
\end{theorem}
\begin{proof}
    See Section~\ref{sec:rect-proof}.
\end{proof}

\Needspace{10\baselineskip}
\begin{defn}[Remaining passage time from a lower set]\label{def:growth}
Fix $R\subseteq\Lambda$ and $\sigma^\Lambda$ as in Definition~\ref{def:rect}.
For a lower set $A\subseteq R$ and $s\ge0$, define the increasing set-valued process $(G^A_{s,t})_{t\ge s}$ as follows. Set
$G^A_{s,s}=A$. At a legal ring of $\sigma^\Lambda$ at $x\in R$ and time $t>s$, set
$G^A_{s,t}=G^A_{s,t-}\cup\{x\}$ if
$\mathcal N(x)\cap R\subseteq G^A_{s,t-}$, and leave $G^A_{s,t}$ unchanged
otherwise. We make an observation that is used frequently: if $A\subseteq R$ is lower, then $G^A_{s,t}$ is lower for every $t\ge s$. To see this, note that a site enters $G^A_{s,t}$ only after its predecessors in $R$ have already entered.

We say that $x$ is \emph{reached by time $t$ from $A$ at $s$} when
$x\in G^A_{s,t}$. Define the \emph{remaining duration} $F_s(A)$ and its
mean $m(A)$ from time zero  by
\begin{equation}\label{eq:remaining}
 F_s(A)=\inf\{u\ge0:G^A_{s,s+u}=R\},\qquad m(A)=\EE F_0(A).
\end{equation}
\end{defn}

We make some basic observations about this notation. Write $G_t=G^\varnothing_{0,t}$.
A site first enters $G_t$ at its first legal ring after all its predecessors
in $R$ have entered. Induction in height using \eqref{eq:rect-recursion} 
gives
\begin{equation}\label{eq:reached-set-times}
 G_t=\{x\in R:t_x\le t\},\qquad t\ge0.
\end{equation}
Every $x\in R$ lies on a directed path to the upper corner. Since
$t_x$ is nondecreasing along such a path, $G_t=R$ exactly when
$T_R^\Lambda\le t$. Thus
\begin{equation}\label{eq:growth-passage-time}
 F_0(\varnothing)=T_R^\Lambda.
\end{equation}

\subsection{Proof sketch for Theorem~\ref{thm:main}}\label{sec:sketch}

\subsubsection{Reduction to concentration of the passage time}
We begin in Section~\ref{sec:mixing} by relating the mixing distance $d_n(t)$ to the corner passage time $T_n$. For every $\alpha\in(0,1)$,
Proposition~\ref{prop:mixing-comparison} says there exists  $w_q(\alpha)<\infty$,
independent of $n$, such that
\begin{equation*}
  \PP(T_n>t+w_q(\alpha))-\alpha
  \le d_n(t)\le\PP(T_n>t),\qquad t\ge0.
\end{equation*}
The upper bound follows from Proposition~\ref{prop:passage-coupling} by a coupling argument. For the lower bound, the conditional probability of no legal ring at the upper corner during a subsequent time interval is a bounded function of the configuration at time $t$. We then compare its mean for the process started from all ones with its equilibrium counterpart, which is controlled by Lemma~\ref{lem:chronological}.

Corollary~\ref{cor:mixing-from-concentration} of Proposition~\ref{prop:mixing-comparison}, together with Cauchy-Schwarz, gives
\[
 |t_{\mathrm{mix}}^{(n)}(\varepsilon)-\EE T_n|
 \le C_{q,\varepsilon}\bigl(1+\EE|T_n-\EE T_n|\bigr)
 \le C_{q,\varepsilon}\bigl(1+\sqrt{\Var(T_n)}\bigr).
\]
Since $c_qn\le\EE T_n\le C_qn$ (see \eqref{eq:linear-mean-section} for details), the desired cutoff follows from the
variance bound \eqref{eq:main-concentration} for $T_n$.

\subsubsection{Reduction to bounds on martingale differences}

To prove concentration of $T_n$, we construct an associated
Doob martingale. Put $D=dn$ and
\[
 L=\lceil \vartheta_q\log(D+1)\rceil,
\]
where the fixed constant $\vartheta_q$ is chosen in \eqref{eq:scales}.
Let $\mathcal G_t$ be the $\sigma$-algebra generated by $\sigma^{\Lambda_n}(0)$ and
the marked clocks in $\LambdaN$ through time $t$. Let $j_*=\lceil(\tau_q+1)D/L\rceil$, where $\tau_q$
is from \eqref{eq:tail}.
Take $\mathcal F_0$ trivial and define
\[
 \mathcal F_j=\mathcal G_{jL},\qquad
 M_0=\EE T_n,\qquad
 M_j=\EE[T_n\mid\mathcal F_j]
 \quad(1\le j\le j_*).
\]
By orthogonality of martingale increments and the fact
that $M_{j_*}=\EE[T_n\mid\mathcal F_{j_*}]$ is the
$L^2$-projection of $T_n$ onto $\mathcal F_{j_*}$,
\begin{align*}
\Var(T_n)
 &=\|T_n-M_{j_*}\|_2^2
   +\sum_{j=1}^{j_*}\|M_j-M_{j-1}\|_2^2\\
 &\le \EE[(T_n-j_*L)_+^2]
   +\sum_{j=1}^{j_*}\|M_j-M_{j-1}\|_2^2.
\end{align*}
The first term is bounded by a simple tail estimate
(see Lemma~\ref{lem:fill}). Since $j_*L^2=O_q(n\log(n+1))$, to prove
\eqref{eq:main-concentration}, it suffices to show
\begin{equation}\label{eq:martingale-increment-bound}
 \|M_j-M_{j-1}\|_2\le C_qL,
 \qquad 1\le j\le j_*.
\end{equation}

By \eqref{eq:square-passage-identification}, $T_n=T_{\Lambda_n}^{\Lambda_n}$ under the same-noise coupling.
Hence, it suffices to establish \eqref{eq:martingale-increment-bound} in the setting of box passage times $T_R^{\Lambda}$, which allows us to exploit the stationarity of $\sigma^{\Lambda}$. This is established in Lemma~\ref{lem:increment}, which is the main estimate in the proof.

\subsubsection{Strategy for Proving Lemma~\ref{lem:increment}}\label{sec:proof-sketch-3}

Fix a box $R\subseteq\Lambda$
with side lengths $a_1,\ldots,a_d$, and set $D=\sum_i a_i$.
Let $\sigma^\Lambda$ be a stationary North-East process on $\Lambda$,
as defined in Definition~\ref{def:rect}.
We use the same choices of $L$ and $j_*$ as above, with this value of $D$.
Let $\mathcal G_t$ be the $\sigma$-algebra generated by
$\sigma^\Lambda(0)$ and the marked clocks in $\Lambda$
through time $t$, and define $\mathcal F_j$ and $M_j$
as above, with $T_R^\Lambda$ in place of $T_n$.

Define $s_j=(j-1)L$ and $w_j=(j+1)L$, and write
\begin{equation*}
T_R^\Lambda
=T_R^\Lambda\wedge s_j
 +(T_R^\Lambda\wedge w_j-T_R^\Lambda\wedge s_j)
 +F_{w_j}(G_{w_j}).
\end{equation*}
The first term is $\mathcal F_{j-1}$-measurable,
and the second is bounded by $2L$.
The main difficulty is thus to control
$F_{w_j}(G_{w_j})$, which depends on both the
reached lower set $G_{w_j}$ and the future dynamics.
We approximate $G_{w_j}$ from below and above
by two $\mathcal F_{j-1}$-measurable lower sets
$I_j$ and $J_j$, with the upper bound holding
outside a rare event.
For each $B\in\{I_j,J_j\}$, we then approximate
the remaining passage time $F_{w_j}(B)$
by its mean $m(B)$.

To make this precise, put $I_j=G_{s_j}$ and $J_j=U^k(G_{s_j})$,
where $k=\lceil 2deL+(d+4)\log(D+1)\rceil$.
Define
\begin{equation}\label{eq:increment-predictor}
 \widehat M_{j-1}=T_R^\Lambda\wedge s_j+m(I_j),
 \qquad
 E_j=\{G_{w_j}\not\subseteq J_j\}.
\end{equation}
By construction, $I_j\subseteq G_{w_j}$ always,
while $G_{w_j}\subseteq J_j$ on $E_j^c$ 
(we will later check that the probability of this event is close to 1; see Lemma~\ref{lem:advance}).
Both $T_R^\Lambda\wedge s_j$ and $I_j$ are
$\mathcal F_{j-1}$-measurable.
Since $M_{j-1}=\EE[M_j\mid\mathcal F_{j-1}]$,
$L^2$ projection gives
\begin{equation}\label{eq:sketch-projection}
 \|M_j-M_{j-1}\|_2
 \le\|M_j-\widehat M_{j-1}\|_2.
\end{equation}
By the above decomposition of $T_R^\Lambda$ and the monotonicity of remaining passage times in
\eqref{eq:lower-set-monotonicity},
\[
T_R^\Lambda\wedge s_j
 +F_{w_j}(J_j)(1-\mathbf1_{E_j})
\le T_R^\Lambda
\le T_R^\Lambda\wedge s_j+2L+F_{w_j}(I_j).
\]
Taking conditional expectations given $\mathcal F_j$
leads to the following estimate, which we prove in
Lemma~\ref{lem:increment}:
\begin{equation}\label{eq:sketch-comparison-bound}
\begin{aligned}
 \|M_j-\widehat M_{j-1}\|_2
 \le{}&2L+\|m(I_j)-m(J_j)\|_2
       +\|\EE[F_{w_j}(\varnothing)\one_{E_j}
\mid\mathcal F_j]\|_2\\
 &+\sum_{B\in\{I_j,J_j\}}
   \big\|\EE[F_{w_j}(B)\mid\mathcal F_j]-m(B)\big\|_2.
\end{aligned}
\end{equation}

Lemma~\ref{lem:fill} bounds $m(I_j)-m(J_j)$
in terms of the longest directed path in
$J_j\setminus I_j$, whose length is at most
$k=O_q(L)$ by \eqref{eq:depth}.
Lemma~\ref{lem:advance} shows that
$E_j$ is sufficiently rare, so H\"older's inequality
and a fourth-moment bound make
$\|\EE[F_{w_j}(\varnothing)\one_{E_j}\mid\mathcal F_j]\|_2$ negligible.
Finally, Lemma~\ref{lem:selection} gives a mixing bound for any
$\mathcal G_{jL}$-measurable lower set. Applying it to $I_j$ and $J_j$
and using our choice of $L$ bounds the last sum by $C_q$.
Together, these estimates yield \eqref{eq:martingale-increment-bound}.

\subsection{Proof sketch for Theorem~\ref{thm:shape}}\label{sec:proof-sketch}
Sections~\ref{sec:rectangles}--\ref{sec:uniform} prove
Theorem~\ref{thm:shape}. In this sketch, $\sigma^{\rm e}$ denotes a stationary
full-lattice North-East process.

The main step in the proof of Theorem~\ref{thm:shape} is proving that
$b(\lfloor nv\rfloor_1)/n$ converges for each $v\in\mathbb Z_{\ge0}^d\setminus\{0\}$.
For this step, it suffices to establish, for every nonempty
$I\subseteq[d]$ and all integer vectors $r,s\in F_I$,
\begin{equation}\label{eq:overview-concat}
 b(\lfloor r+s\rfloor_1)\ge b(\lfloor r\rfloor_1)+b(\lfloor s\rfloor_1)-C_q\wscale(D),
\end{equation}
where $D=\|\lfloor r+s\rfloor_1\|_1$. 
The key idea in the proof of \eqref{eq:overview-concat} is to bound the change in the box passage time $B_R^{\sigma^{\rm e}}(u)$ as the common boundary time $u$ changes,
as in Lemma~\ref{lem:weak-concat}.

To see why \eqref{eq:overview-concat} suffices, fix $v$ and let
$I=\{i\in[d]:v_i>0\}$. Taking $r=nv$ and $s=mv$ in
\eqref{eq:overview-concat} shows that $(-b(\lfloor nv\rfloor_1))$ is nearly subadditive.
Since the defect $\wscale$ satisfies the summability condition  
\[
 \sum_{n\ge 2}\frac{\wscale(n)}{n^2}<\infty,
\]
the nearly subadditive sequence theorem of \cite[Theorem~3]{FurediRuzsa2020}, applied in
Lemma~\ref{lem:ray-means}, gives convergence of $b(\lfloor nv\rfloor_1)/n$.

Having obtained convergence of the rescaled mean passage times
$b(\lfloor nv\rfloor_1)/n$ along every integer direction $v$,
Section~\ref{sec:uniform} completes the proof by establishing
almost-sure convergence in all directions. We first obtain
almost-sure convergence along integer directions by bounding
the variance of the passage times, and then extend this
convergence to rational directions. Finally, a covering
argument, together with coordinatewise monotonicity of the passage
times, allows us to fill in all
intermediate directions.

\section{Passage times and mixing}\label{sec:mixing}

Proposition~\ref{prop:mixing-comparison} compares $\PP(T_n>t)$ with the total-variation distance $d_n(t)$.
Throughout this section, couple the processes $\eta^\xi$
and a stationary North-East process $\sigma^{\LambdaN}$ on $\LambdaN$ with the same marked clocks,
as in Definition~\ref{def:same-noise}.

We use the following estimate from \cite[Lemma~3.3]{Chleboun2026},
with the constant given by
\cite[Remark~2.2 and Proposition~3.2]{Chleboun2026}.

\begin{lemma}\label{lem:chronological}
For fixed $q\in(q_c,1)$, there is $\kappa_q>0$ such that the
following holds uniformly in $n$. Let $r\ge1$ be an integer and
let $x_1,\ldots,x_r\in\LambdaN$ be a sequence of sites, with
repetitions allowed. Let $[s_j,t_j)$, $1\le j\le r$, be a sequence
of nonoverlapping intervals satisfying
$0\le s_1<t_1\le s_2<t_2\le\cdots\le s_r<t_r$.
For a stationary North-East process $\sigma^{\LambdaN}$,
\begin{equation}\label{eq:chronological}
  \PP\left(
    \bigcap_{j=1}^r
    \{\sigma^{\LambdaN}\text{ has no legal ring at }x_j
       \text{ during }[s_j,t_j)\}
  \right)
  \le
  \exp\left\{-\kappa_q\sum_{j=1}^r(t_j-s_j)\right\}.
\end{equation}
\end{lemma}

\begin{proof}
Since our update family $\{-\mathcal P\}$ is oriented
and $q_c<q<1$, the spectral gap of the North-East process on
$\mathbb Z^d$ is strictly positive by
\cite[Remark~2.2]{Chleboun2026}. With $\kappa_q=\kappa$ as in
\cite[Proposition~3.2]{Chleboun2026}, inequality \eqref{eq:chronological}
follows from \cite[Lemma~3.3]{Chleboun2026}.
\end{proof}

\subsection{Passage times and coupling upper bound}

Since the finite cube with frozen zero exterior is irreducible \cite[Section~2.2]{Chleboun2026}, the times
$H_x$ are almost surely finite.
We first show that $\eta^\xi_x(t) = \sigma_x^{\LambdaN}(t)$ for all initial configurations $\xi\in\Omega_n$ and every
time $t\ge H_x$; see Proposition~\ref{prop:passage-coupling}.  The proof closely follows the induction argument in \cite[Lemma~3.4]{Chleboun2026}.

\begin{proposition}\label{prop:passage-coupling}
Under the same-noise coupling, almost surely, for every
$x\in\LambdaN$ and every $\xi\in\Omega_n$,
\begin{equation}\label{eq:permanent-coupling}
  \eta_x^\xi(t)=\sigma_x^{\LambdaN}(t),
  \qquad t\ge H_x.
\end{equation}
Moreover,
\begin{equation}\label{eq:stationary-passage-recursion}
  H_x
  =\ell_x^{\sigma^{\LambdaN}}\!\left(
    \max_{y\in\mathcal N(x)}H_y
  \right).
\end{equation}
\end{proposition}

\begin{proof}
We will prove \eqref{eq:permanent-coupling} by induction on $h(x)$. Because the boundary is frozen with values identically 0, $H_{\vec{1}}$ is the first ring time at $\vec{1}$, and at this time
all processes update to the same mark. Since they share the
same clocks and marks, \eqref{eq:permanent-coupling} holds
for all $t\ge H_{\vec{1}}$. At $\vec{1}$, \eqref{eq:stationary-passage-recursion} reads
$H_{\vec{1}}=\ell_{\vec{1}}^{\sigma^{\LambdaN}}(0)$, since all predecessor times are zero.

Now fix $x\in\LambdaN\setminus\{\vec{1}\}$ and suppose that
\eqref{eq:permanent-coupling} holds at every $y\in\mathcal N(x)\cap\LambdaN$. Set
\[
  \underline H_x=\max_{y\in\mathcal N(x)}H_y.
\]
By the induction hypothesis and the frozen boundary
conditions, for every $\xi\in\Omega_n$ and $i\in[d]$,
\begin{equation}\label{eq:passage-predecessors-agree}
  \eta^\xi_{x-e_i}(t)
  =\sigma^{\LambdaN}_{x-e_i}(t),
  \qquad t\ge \underline H_x.
\end{equation}
Consequently, the legal rings at $x$ after $\underline H_x$ coincide
in $\eta^\xi$ and $\sigma^{\LambdaN}$ for every $\xi\in\Omega_n$.

Moreover, there exists a predecessor
$y\in\mathcal N(x)\cap\LambdaN$ such that $H_y=\underline H_x$.
By the initial condition of $\eta^{\one}$ and the definition of $H_y$ in
\eqref{eq:def-H},
\[
  \eta_y^{\one}(t)=1,
  \qquad 0\le t<\underline H_x.
\]
Thus no ring at $x$ before $\underline H_x$ is legal in
$\eta^{\one}$. Since distinct Poisson clocks almost surely
never ring simultaneously, we have $H_x>\underline H_x$.
Since $H_x>\underline H_x$ is a legal-ring time in $\eta^{\one}$,
it is also legal in every $\eta^\xi$ and $\sigma^{\LambdaN}$.
As all processes use the same mark,
\[
  \eta_x^\xi(H_x)
  =\sigma_x^{\LambdaN}(H_x)
  =\beta_x(H_x).
\]
At each subsequent ring at $x$, \eqref{eq:passage-predecessors-agree}
gives the same legality in $\eta^\xi$ and $\sigma^{\LambdaN}$, and the mark is common.
Hence $\eta_x^\xi(t)=\sigma_x^{\LambdaN}(t)$ for all $t\ge H_x$, proving
\eqref{eq:permanent-coupling} at $x$.

Since the legal rings at $x$ in $\eta^{\one}$ and $\sigma^{\LambdaN}$ coincide after
$\underline H_x$ and $H_x>\underline H_x$, we also have
\[
  H_x
  =\ell_x^{\eta^{\one}}(\underline H_x)
  =\ell_x^{\sigma^{\LambdaN}}(\underline H_x),
\]
which proves \eqref{eq:stationary-passage-recursion}.
\end{proof}

For $x\preceq y$ in $\LambdaN$, iterating
\eqref{eq:stationary-passage-recursion} along a directed path from $x$ to $y$
gives $H_x\le H_y$. In particular,
\[
  T_n=\max_{x\in\LambdaN}H_x.
\]
The coupling inequality and Proposition~\ref{prop:passage-coupling} give
\begin{equation}\label{eq:mixing-upper}
  d_n(t)\le\PP(T_n>t).
\end{equation}

\subsection{A mixing lower bound}

\begin{proposition}[Passage-time and mixing comparison]
\label{prop:mixing-comparison}
Let $\kappa_q$ be as in Lemma~\ref{lem:chronological}.
For $\alpha\in(0,1)$, set
\[
 w_q(\alpha)=\kappa_q^{-1}\log(1/\alpha).
\]
Then, for every $n\ge1$,
\begin{equation}\label{eq:mixing-comparison}
 \PP(T_n>t+w_q(\alpha))-\alpha
 \le d_n(t)\le\PP(T_n>t),
 \qquad t\ge0.
\end{equation}
\end{proposition}

\begin{proof}
The upper bound is \eqref{eq:mixing-upper}.
For the lower bound, write $x_*=(n,\ldots,n)$ and, for $s>0$, define
\[
 f_s(\xi)=\PP\bigl(\eta^\xi\text{ has no legal ring at }x_*
                         \text{ during }(0,s]\bigr),
 \qquad \xi\in\Omega_n.
\]
We have $0\le f_s\le1$. Write $\pi_n f_s$ for the mean of $f_s$
under $\pi_n$. Lemma~\ref{lem:chronological} gives
\[
 \pi_n f_s\le e^{-\kappa_qs}.
\]
The choice of open or closed endpoints does not affect
this probability, since the probability of a clock ringing at any time is 0.
On $\{T_n>t+s\}$, the all-one process has no legal ring at $x_*$
during $(t,t+s]$, because $T_n=H_{x_*}$.
Independence of the future marked clocks and the bound $0\le f_s\le1$
therefore give
\[
 \PP(T_n>t+s)
 \le \EE[f_s(\eta^{\one}(t))]
 \le d_n(t)+\pi_n f_s
 \le d_n(t)+e^{-\kappa_qs}.
\]
Taking $s=w_q(\alpha)$ proves the lower bound.
\end{proof}

\begin{corollary}\label{cor:mixing-from-concentration}
Let
\[
  a_n=\EE T_n,
  \qquad
  R_n=\EE|T_n-a_n|.
\]
For every $\varepsilon\in(0,1)$,
\begin{align}
  t_{\mathrm{mix}}^{(n)}(\varepsilon)
  &\le a_n+\frac{R_n}{\varepsilon},
  \label{eq:mixing-upper-concentration}\\
  t_{\mathrm{mix}}^{(n)}(\varepsilon)
  &\ge
  a_n-\frac{4R_n}{1-\varepsilon}
  -w_q\!\left(\frac{1-\varepsilon}{4}\right).
  \label{eq:mixing-lower-concentration}
\end{align}

\end{corollary}

\begin{proof}
If $R_n=0$, then $T_n=a_n$ almost surely. Inequality~\eqref{eq:mixing-comparison}
gives $d_n(a_n)=0$ and $d_n(t)\ge1-\alpha$ whenever $0\le t<a_n-w_q(\alpha)$.
Taking $\alpha=(1-\varepsilon)/4$ gives both mixing-time bounds in this case.

Suppose $R_n>0$. At $t=a_n+R_n/\varepsilon$, \eqref{eq:mixing-upper} and
Markov's inequality give
$d_n(t)\le\PP(T_n-a_n>R_n/\varepsilon)\le\varepsilon$, proving
\eqref{eq:mixing-upper-concentration}. For \eqref{eq:mixing-lower-concentration}, set
\[
  \alpha=\frac{1-\varepsilon}{4},
  \qquad
  r_n=\frac{4R_n}{1-\varepsilon},
  \qquad
  t=a_n-r_n-w_q(\alpha).
\]
If $t<0$, the lower bound follows from $t_{\mathrm{mix}}^{(n)}(\varepsilon)\ge0$.
Assume henceforth that $t\ge0$. Then
\begin{align*}
  \PP(T_n>t+w_q(\alpha))
  &=\PP(T_n>a_n-r_n)= 1- \PP(T_n\leq a_n-r_n)\\
  &\geq 1- \PP(|T_n-a_n|\geq r_n)\ge1-\frac{R_n}{r_n}
  =1-\alpha.
\end{align*}
The lower bound in \eqref{eq:mixing-comparison} gives
$d_n(t)\ge1-2\alpha>\varepsilon$, proving
\eqref{eq:mixing-lower-concentration}.
\end{proof}

\section{Passage times from lower sets}\label{sec:geometry}

This section bounds $m(I_j)-m(J_j)$ and the contribution of the event $E_j$ in \eqref{eq:sketch-comparison-bound}.

Throughout this section and Section~\ref{sec:martingale}, fix a box $R\subseteq\Lambda$ with side-length sum $D$, and let $\sigma^\Lambda$ be the stationary process on the finite cube $\Lambda$ (as in Definition~\ref{def:rect}).
Lemma~\ref{lem:fill} bounds the mean
difference $m(A)-m(B)$ by the length of the longest directed path in
$B\setminus A$ and a logarithmic term. For \(A=G_{s_j}\) and \(B=U^k(G_{s_j})\), this length is at most \(k\).

\subsection{Bounds for Nested Lower Sets}

Recall that the notation for the processes $G^A_{s,t}$ defined in Definition~\ref{def:growth} elides the specific North-East process being used; in this section we always use a single copy of $\sigma^\Lambda$, so in particular for distinct lower sets $A,B\subseteq R$ the processes $G^A_{s,t}$, $G^B_{s,t}$ are coupled to use the same legal rings. Recall also the definition of $F_s(A)$ in
\eqref{eq:remaining}.
 
We point out some properties of $G_{s,t}^A$ and $F_s(A)$ that will be used throughout the remainder of this section.
Induction over successive rings gives
\begin{equation}\label{eq:lower-set-monotonicity}
 A\subseteq B\quad\Longrightarrow\quad
 G^A_{s,t}\subseteq G^B_{s,t},\qquad F_s(B)\le F_s(A),\qquad t\ge s.
\end{equation}
For a lower set $A\subseteq R$ and $0\le s\le w\le t$, the processes
$G^A_{s,t}$ and $G^{G^A_{s,w}}_{w,t}$ agree at $w$ and obey the same rule
at each subsequent legal ring. Thus
\begin{equation}\label{eq:growth-restart}
 G^A_{s,t}=G^{G^A_{s,w}}_{w,t},\qquad 0\le s\le w\le t.
\end{equation}
Taking $s=0$ and $A=\varnothing$ in \eqref{eq:growth-restart} gives
\begin{equation}\label{eq:restart}
 F_w(G_w)=(T_R^\Lambda-w)_+.
\end{equation}
For a lower set $A\subseteq R$ and
$s\ge0$, stationarity of $\sigma^\Lambda$ gives
\begin{equation}\label{eq:duration-stationarity}
 \Law(F_s(A))=\Law(F_0(A)),\qquad \EE F_s(A)=m(A).
\end{equation}

\begin{defn}[Distance between two lower sets]\label{def:path-difference}
For lower sets $A\subsetneq B\subseteq R$, let $d(A,B)$ be the maximum
length of a directed path in $B\setminus A$. Set
$d(A,A)=0$ for each lower set $A\subseteq R$.
\end{defn}

\begin{lemma}\label{lem:fill}
For lower sets $A\subseteq B \subseteq R$ and $s,u\ge0$,
\begin{align}
 \PP(B\not\subseteq G^A_{s,s+u})
    &\le C_q\,|B\setminus A|\,\exp\{C_q d(A,B)-c_qu\},\label{eq:fill}\\
 0\le m(A)-m(B)&\le C_q\{d(A,B)+\log(D+1)\}.\label{eq:width}
\end{align}
In particular, there are constants $\tau_q,C_q,c_q>0$ depending only on $q$ and $d$ such that
\begin{equation}\label{eq:tail}
 \PP(F_s(\varnothing)>\tau_qD+u)\le C_q e^{-c_qu},\qquad
 \|F_s(\varnothing)\|_4=\|T_R^\Lambda\|_4\le C_qD.
\end{equation}
\end{lemma}

\begin{proof}
If $A=B$, then $B\subseteq G^A_{s,s+u}$ and $m(A)-m(B)=0$.
In our proof of \eqref{eq:fill} and \eqref{eq:width}, we may therefore assume that
$A\subsetneq B$. Put $m=d(A,B)$. We adapt the backward construction in
\cite[Lemma~3.5]{Chleboun2026}. Fix $v>\log(d+1)/\kappa_q$, where
$\kappa_q$ is from Lemma~\ref{lem:chronological}, and set
$K=\lfloor u/v\rfloor$. For $0\le i<K$, put
$\mathcal J_i=[s+iv,s+(i+1)v)$.

Fix $x\in B\setminus A$. On $\{x\notin G^A_{s,s+u}\}$ we also have
$x\notin G^A_{s,s+Kv}$, since $Kv\le u$. Set $z_K=x$. We next construct a sequence $z_{K-1},\ldots,z_0$ by backward induction that satisfies
\begin{equation}\label{eq:fill-missing}
 z_i\in B\setminus G^A_{s,s+iv},\qquad 0\le i\le K.
\end{equation}
For the base case $i=K$, $z_K=x\in B\setminus G^A_{s,s+Kv}$.
Suppose \eqref{eq:fill-missing} holds at $i+1$. If
$(\mathcal N(z_{i+1})\cap R)\setminus G^A_{s,s+iv}$ is nonempty,
choose its lexicographically first element as $z_i$. Since $B$ is lower, $z_i\in B\setminus G^A_{s,s+iv}$. Otherwise
put $z_i=z_{i+1}$. Then $z_i\notin G^A_{s,s+iv}$ since
$G^A_{s,s+iv}\subseteq G^A_{s,s+(i+1)v}$. This proves
\eqref{eq:fill-missing} at $i$. 

Whenever $z_i=z_{i+1}$, we have
$\mathcal N(z_{i+1})\cap R\subseteq G^A_{s,s+iv}$. Almost surely no
clock rings at the deterministic time $s+iv$. A legal ring at $z_{i+1}$
during $\mathcal J_i$ would therefore occur after $s+iv$ and put $z_{i+1}$ in
$G^A_{s,s+(i+1)v}$,
contrary to \eqref{eq:fill-missing}.
Thus, every stay $z_i=z_{i+1}$ in the backward construction implies that there is no legal ring at $z_{i+1}$ during $\mathcal J_i$.

Every $z_i$ belongs to $B\setminus A$. Deleting consecutive repetitions
from $(z_0,\ldots,z_K)$ gives a directed path in $B\setminus A$, so
$z_i\ne z_{i+1}$ for at most $m-1$ indices. For each $x\in B\setminus A$, consider the deterministic sequences
$\gamma=(w_0,\ldots,w_K)$ in $B\setminus A$ with $w_K=x$ and
$w_i\in\{w_{i+1}\}\cup\mathcal N(w_{i+1})$. There are at most $(d+1)^K$ such sequences.
For each such $\gamma$, let
\[
 E_\gamma=\bigcap_{\substack{0\le i<K\\ w_i=w_{i+1}}}
       \{\sigma^\Lambda\text{ has no legal ring at }w_{i+1}\text{ during }\mathcal J_i\}.
\]
If $x\notin G^A_{s,s+u}$, the sequence in \eqref{eq:fill-missing} gives
one $\gamma$ for which $E_\gamma$ occurs. For every fixed $\gamma$,
removing repetitions leaves at most $m$ sites, hence at least $K-m$ indices
with $w_i=w_{i+1}$. For $K\ge m$, \eqref{eq:chronological} gives
$\PP(E_\gamma)\le e^{-\kappa_q v(K-m)}$. Summing this first over $\gamma$
ending at $x$, then over $x\in B\setminus A$, gives
\[
 \PP(B\not\subseteq G^A_{s,s+u})
 \le |B\setminus A|\,(d+1)^K e^{-\kappa_q v(K-m)}.
\]
Since $\kappa_q v>\log(d+1)$ and $K>u/v-1$, we obtain \eqref{eq:fill} in the case $K\ge m$.
When $K<m$ we have $u<vm$, so $C_qm-c_qu\ge0$ for $C_q\ge c_qv$.
Since $|B\setminus A|\ge1$, \eqref{eq:fill} also holds in this case.

For $A=\varnothing$ and $B=R$, $d(\varnothing,R)=D-d+1$ and
$|R|\le D^d$. With $\tau_q$ sufficiently large, \eqref{eq:fill} at
time $s+\tau_qD+u$ gives $\PP(F_s(\varnothing)>\tau_qD+u)\le C_qe^{-c_qu}$.
Consequently,
\[
 \EE[F_s(\varnothing)^4]
 \le (\tau_qD)^4+4C_q\int_0^\infty(\tau_qD+u)^3e^{-c_qu}\,du
 \le C_qD^4.
\]
The identity \eqref{eq:growth-passage-time} and stationarity
\eqref{eq:duration-stationarity} give
$\Law(F_s(\varnothing))=\Law(T_R^\Lambda)$, completing \eqref{eq:tail}.

To prove \eqref{eq:width}, set $w=\rho_q(m+\log(D+1))$ and $E=\{B\not\subseteq G^A_{0,w}\}$, where $\rho_q>0$ is to be chosen. By \eqref{eq:fill} and $|B\setminus A|\le D^d$, we can choose $\rho_q$ sufficiently large, depending only on $q$ and $d$, so that $\PP(E)\le(D+1)^{-12}$. 
On $E^c$, \eqref{eq:growth-restart} and \eqref{eq:lower-set-monotonicity} give
\[
 F_0(A)\le w+F_w(G^A_{0,w})\le w+F_w(B).
\]
On $E$, \eqref{eq:lower-set-monotonicity} and
\eqref{eq:growth-passage-time} give $F_0(A)\le T_R^\Lambda$.
Taking expectations and using
$F_w(B)\ge0$ gives
\[
 m(A)\le w+\EE F_w(B)+\|T_R^\Lambda\|_2\PP(E)^{1/2}.
\]
Since $B$ and $w$ are deterministic, \eqref{eq:duration-stationarity}
gives $\EE F_w(B)=m(B)$.
By \eqref{eq:tail}, $\|T_R^\Lambda\|_2\le C_qD$. Thus
\[
 0\le m(A)-m(B)\le \rho_q(m+\log(D+1))+C_qD(D+1)^{-6},
\]
where the lower bound follows from \eqref{eq:lower-set-monotonicity}.
This proves \eqref{eq:width}.
\end{proof}

\subsection{Geometry of lower sets}\label{sec:path-geometry}

For a lower set $A\subseteq R$, recall the definition of $U(A)$ in \eqref{def:expand} and define $\nu_A(x)=\inf\{k\ge0:x\in U^k(A)\}$ for $x\in R$, and set
$\nu_A(x)=0$ for $x\notin R$. We now give some basic facts about $U^k(A)$ and $\nu_A$.

Every site that is in $R$ and is a predecessor of a site in $U(A)$ belongs to $A \subseteq U(A)$, so $U(A)$ is lower. Because $U^0(A)=A$, $\nu_A(x)=0$ on $A$. Induction in
$h(x)$ gives $\nu_A(x)<\infty$ on $R$: once all predecessors of $x$
have entered, the next step includes $x$. Thus for $x\in R\setminus A$,
\[
 \nu_A(x)=1+\max_{y\in\mathcal N(x)}\nu_A(y).
\]
The length of the longest directed path in $R\setminus A$ ending at $x$
satisfies the same recursion. Induction on $h(x)$ therefore gives
\begin{equation}\label{eq:step-path-length}
 \nu_A(x)=\max\{\ell:(y_1,\ldots,y_\ell)\text{ is a directed path in }
                     R\setminus A,\ y_\ell=x\},\qquad x\in R\setminus A.
\end{equation}
If $A\subsetneq B$ and $B$ is lower, every path in
\eqref{eq:step-path-length} ending in $B$ lies in $B\setminus A$. Hence
$\max_{x\in B}\nu_A(x)=d(A,B)$. Thus, for all lower sets $A\subseteq B$
and integers $k\ge0$, including $A=B$, we have
\begin{equation}\label{eq:depth}
 B\subseteq U^k(A)\quad\Longleftrightarrow\quad d(A,B)\le k.
\end{equation}

\begin{lemma}\label{lem:advance}
For $s,v\ge0$ and integers $k\ge1$, except on an event of
probability at most $D^d(dev/(k+1))^{k+1}$,
\begin{equation}\label{eq:advance}
 G^A_{s,s+v}\subseteq U^k(A)\qquad
 \text{for every lower set } A\subseteq R.
\end{equation}
\end{lemma}

\begin{proof}
If $x\in G^A_{s,s+v}\setminus U^k(A)$, then $\nu_A(x)>k$ by
the definition of $\nu_A$. Equation~\eqref{eq:step-path-length} therefore
gives a directed path of at least $k+1$ sites in $R\setminus A$ ending at $x$.
By Definition~\ref{def:growth}, each site on the path is reached at a
legal ring after its predecessor on the path, during $(s,s+v]$.
Thus a failure of \eqref{eq:advance} for any $A$ requires clock
rings at the sites of some directed path of $k+1$ sites in increasing time order.

For a fixed directed path $\gamma=(x_1,\ldots,x_{k+1})$ in $R$, let
$N_\gamma$ count the tuples $(u_1,\ldots,u_{k+1})$ with
$u_i\in\mathcal T_{x_i}$ and $s<u_1<\cdots<u_{k+1}\le s+v$.
Because every directed step increases the height, 
the sites of $\gamma$ are distinct. Independence of their rate-one
Poisson clocks gives
\[
\EE N_\gamma
=\int_{s<u_1<\cdots<u_{k+1}\le s+v}
du_1\cdots du_{k+1}
=\frac{v^{k+1}}{(k+1)!},
\]
since the simplex $\{(u_1,\ldots,u_{k+1}):s<u_1<\cdots<u_{k+1}\le s+v\}$ occupies $1/(k+1)!$ of the cube $(s,s+v]^{k+1}$.
There are at most $|R|d^k$ choices of $\gamma$. Hence
\[
 \PP\bigl(\exists A\text{ lower}: G^A_{s,s+v}\not\subseteq U^k(A)\bigr)
 \le \sum_\gamma \PP(N_\gamma\ge1)
 \le |R|d^k\frac{v^{k+1}}{(k+1)!}
 \le D^d\left(\frac{d \, e \,v}{k+1}\right)^{k+1}.
\]
\end{proof}

\section{Passage-time concentration and cutoff}\label{sec:martingale}

We continue to use notation established at the start of Section \ref{sec:geometry}. Lemma~\ref{lem:selection} controls the last term in \eqref{eq:sketch-comparison-bound} by bounding the difference
between $\EE[F_{t+g}(B)\mid\mathcal G_t]$ and $m(B)$
for a $\mathcal G_t$-measurable lower set $B$.
Lemma~\ref{lem:increment} combines this result
with the estimates from Section~\ref{sec:geometry}, using
\eqref{eq:sketch-projection} and
\eqref{eq:sketch-comparison-bound}, to establish \eqref{eq:martingale-increment-bound} for box passage times. Finally, we use this bound to establish the variance bound
for box passage times in Theorem~\ref{thm:rect}
and prove our cutoff theorem, Theorem~\ref{thm:main}.

\subsection{The conditional mean remaining time}\label{sec:conditional-mean}

Recall that the $\sigma$-algebra $\mathcal G_t$ is generated by $\sigma^\Lambda(0)$ and the
marked clocks in $\Lambda$ through time $t$.

\begin{lemma}\label{lem:selection}
Let $t,g\ge0$. For every $\mathcal G_t$-measurable lower set $B\subseteq R$,
\begin{equation}\label{eq:selection}
 \big\|\EE[F_{t+g}(B)\mid\mathcal G_t]-m(B)\big\|_2
 \le C_qD\bigl(D^de^{-\kappa_q g}+e^{-c_qD}\bigr)^{1/4}.
\end{equation}
\end{lemma}

\begin{proof}
We construct a coupling of $\sigma^\Lambda(t+g)$ with a
configuration $Y\sim\pi_\Lambda$, independent of $\mathcal G_t$,
such that the two agree at every site that has had a legal
ring in $(t,t+g]$.

Let $(Z_x)_{x\in\Lambda}$ be independent Bernoulli$(p)$
variables, independent of the initial configuration and the
marked Poisson processes.
For each $x\in\Lambda$, let $Y_x$ be the mark of the last
legal ring at $x$ in $(t,t+g]$ if such a ring occurs,
and set $Y_x=Z_x$ otherwise.
To see that $Y\sim\pi_\Lambda$ and that $Y$ is independent
of $\mathcal G_t$, order the sites of $\Lambda$ by increasing
height, breaking ties arbitrarily. Condition on $\mathcal G_t$,
all clock times in $(t,t+g]$, and the marks in this interval
and auxiliary variables $Z_y$ at all sites $y$ preceding $x$
in this order. Since every predecessor of $x$ has smaller
height, this determines which rings at $x$ are legal, and hence
whether $Y_x$ is the mark of the last legal ring or $Z_x$.
In either case, the conditional law of $Y_x$ is Bernoulli$(p)$.
Since the preceding $Y_y$ are also determined, the claim follows
by induction.

Start a second process on $\Lambda$ from $Y$ at time $t+g$,
using the same marked clocks as $\sigma^\Lambda$ after $t+g$.
Write $\widetilde F_{t+g}(A)$ for its remaining passage time
from $A$.
Since $B$ is $\mathcal G_t$-measurable and $Y$ and the
subsequent marked Poisson processes are jointly independent
of $\mathcal G_t$, we have
\[
 \EE[\widetilde F_{t+g}(B)\mid\mathcal G_t]=m(B).
\]
Thus, by Jensen's inequality,
\begin{equation}\label{eq:fixed-cont}
\begin{aligned}
 &\big\|\EE[F_{t+g}(B)\mid\mathcal G_t]-m(B)\big\|_2 =
 \big\|\EE[F_{t+g}(B)-\widetilde F_{t+g}(B)
 \mid\mathcal G_t]\big\|_2 \le
 \|F_{t+g}(B)-\widetilde F_{t+g}(B)\|_2.
\end{aligned}
\end{equation}

We now compare the legal rings of the two processes in $R$.
Write $R=[z,z']$ and put
\[
 v=(\tau_q+1)D,\qquad r=\lceil 2dev\rceil,\qquad
 W=\Lambda\cap[z-r\vec{1},z'].
\]
By construction, $\sigma_x^\Lambda(t+g)=Y_x$ whenever
$\ell_x^{\sigma^\Lambda}(t)\le t+g$.
Since $|W|\le C_qD^d$, a union bound and
Lemma~\ref{lem:chronological} give
\begin{equation}\label{eq:averaged-mixing}
\begin{aligned}
 \PP\bigl(\sigma_x^\Lambda(t+g)\ne Y_x
       \text{ for some }x\in W\bigr)
\le\sum_{x\in W}
 \PP\bigl(\ell_x^{\sigma^\Lambda}(t)>t+g\bigr)
 \le C_qD^de^{-\kappa_qg}.
\end{aligned}
\end{equation}

Suppose the two configurations agree on $W$ at time $t+g$.
If a ring at $x\in R$ is legal in only one process, then
some predecessor of $x$ has different spins immediately
before that ring. If this predecessor lies in $W$, it must
have had an earlier ring after $t+g$ that was legal in only
one process. Iterating this argument gives a directed path
from some $y\in\Lambda\setminus W$ to $x$, since the two
processes have the same frozen exterior.
Since $y_i<z_i-r$ for some $i\in[d]$, the path takes at
least $r+1$ steps. Thus there must be clock rings at the
last $r$ sites of the path in increasing time order.

There are at most $|R|d^{r-1}$ choices for the last $r$ sites
of such a path. As in the proof of Lemma~\ref{lem:advance},
the probability of finding such a sequence of rings in
$(t+g,t+g+v]$ is at most
\[
 |R|d^{r-1}\frac{v^r}{r!}
 \le D^d\left(\frac{dev}{r}\right)^r
 \le D^d2^{-r}\le C_qe^{-c_qD}.
\]
If the legal rings in $R$ agree throughout $(t+g,t+g+v]$ and
$F_{t+g}(\varnothing)\le v$, then
\eqref{eq:lower-set-monotonicity} gives
\[
 F_{t+g}(A)=\widetilde F_{t+g}(A)
 \qquad\text{for every lower set }A\subseteq R.
\]
Moreover, \eqref{eq:tail} gives
\[
 \PP(F_{t+g}(\varnothing)>v)\le C_qe^{-c_qD}.
\]
Thus, by the preceding bounds and a union bound,
\[
\begin{aligned}
 \PP\bigl(F_{t+g}(B)\ne\widetilde F_{t+g}(B)\bigr) &\le
 \PP\bigl(\sigma_x^\Lambda(t+g)\ne Y_x
          \text{ for some }x\in W\bigr)\\
 &\qquad+|R|d^{r-1}\frac{v^r}{r!}
       +\PP\bigl(F_{t+g}(\varnothing)>v\bigr)\\
 &\le C_q\bigl(D^de^{-\kappa_qg}+e^{-c_qD}\bigr).
\end{aligned}
\]

Moreover, by \eqref{eq:lower-set-monotonicity},
\[
 |F_{t+g}(B)-\widetilde F_{t+g}(B)|
 \le F_{t+g}(\varnothing)+\widetilde F_{t+g}(\varnothing).
\]
By stationarity, both terms on the right have the law of
$T_R^\Lambda$. Thus \eqref{eq:tail} and H\"older's inequality give
\[
\begin{aligned}
 \|F_{t+g}(B)-\widetilde F_{t+g}(B)\|_2 &\le
 \|F_{t+g}(B)-\widetilde F_{t+g}(B)\|_4
 \PP\bigl(F_{t+g}(B)\ne\widetilde F_{t+g}(B)\bigr)^{1/4}\\
 &\qquad\le C_qD\bigl(D^de^{-\kappa_qg}+e^{-c_qD}\bigr)^{1/4}.
\end{aligned}
\]
Combining this with \eqref{eq:fixed-cont} completes the proof.
\end{proof}

\subsection{Martingale increment bound}\label{sec:one-increment}

Fix $\vartheta_q=\max\{1,(d+4)/\kappa_q\}$ and set
\begin{equation}\label{eq:scales}
 L=\lceil \vartheta_q\log(D+1)\rceil,\qquad
 k=\lceil 2deL+(d+4)\log(D+1)\rceil.
\end{equation}
Then $k\le C_qL$. Also, since $\kappa_q L\ge(d+4)\log(D+1)$,
\begin{equation}\label{eq:balance}
 D^de^{-\kappa_q L}+e^{-c_qD}
 \le (D+1)^{-4}+e^{-c_qD}\le C_q(D+1)^{-4}.
\end{equation}

Let $\mathcal F_0$ be trivial and set
$\mathcal F_j=\mathcal G_{jL}$ for $j\ge1$.
Define the martingale
\[
 M_j=\EE[T_R^\Lambda\mid\mathcal F_j],
 \qquad j\ge0.
\]

\begin{lemma}\label{lem:increment}
With the notation of Section~\ref{sec:proof-sketch-3},
inequality \eqref{eq:sketch-comparison-bound} holds for every $j\ge1$.
Furthermore, there exists $C_q$ so that for every $j\ge1$,
$\|M_j-M_{j-1}\|_2\le C_qL$.
\end{lemma}

\begin{proof}
Fix $j\ge1$ and put
$s_j=(j-1)L$, $t=jL$, and $w_j=(j+1)L$.
Let
\[
 I_j=G_{s_j},\qquad J_j=U^k(I_j),\qquad
 E_j=\{G_{w_j}\not\subseteq J_j\}.
\]
By \eqref{eq:growth-restart}, $G_{w_j}=G^{I_j}_{s_j,w_j}$.
Since Lemma~\ref{lem:advance} holds simultaneously for
every lower set $A$, it also applies to the random lower
set $I_j=G_{s_j}$. Taking $s=s_j$ and $v=w_j-s_j=2L$ therefore gives
\[
 \PP(E_j)\le D^d\left(\frac{2deL}{k+1}\right)^{k+1}
 \le D^d\exp\{-(k+1-2deL)\}\le(D+1)^{-4},
\]
where we used $x\log(x/y)\ge x-y$ for $x\ge y>0$ and \eqref{eq:scales}.
Consequently,
\begin{equation}\label{eq:set-bracket}
 I_j\subseteq G_{w_j}\quad\text{always},
 \qquad G_{w_j}\subseteq J_j\quad\text{on }E_j^c.
\end{equation}

Define $\widehat M_{j-1}$ as in
\eqref{eq:increment-predictor}.
By \eqref{eq:reached-set-times} and
\eqref{eq:growth-passage-time},
\begin{equation}\label{eq:passage-stopping-time}
 \{T_R^\Lambda\le u\}
 =\{G_u=R\}\in\mathcal G_u,\qquad u\ge0.
\end{equation}
For $j\ge2$, this shows that $T_R^\Lambda\wedge s_j$, $I_j$, and
$J_j$ are $\mathcal F_{j-1}=\mathcal G_{s_j}$-measurable.
For $j=1$, these variables are also $\mathcal F_0$-measurable,
since $T_R^\Lambda\wedge s_1=0$, $I_1=\varnothing$, and
$J_1=U^k(\varnothing)$ are deterministic.
By $L^2$ projection, \eqref{eq:sketch-projection} holds.
By \eqref{eq:restart},
\eqref{eq:set-bracket} and
\eqref{eq:lower-set-monotonicity},
\[
\begin{aligned}
 F_{w_j}(J_j)
       -F_{w_j}(\varnothing)\one_{E_j}
 \le T_R^\Lambda -T_R^\Lambda\wedge s_j
 \le 2L+F_{w_j}(I_j).
\end{aligned}
\]
For $B\in\{I_j,J_j\}$, write
\[
 e_B=\EE[F_{w_j}(B)\mid\mathcal F_j]-m(B),\qquad
 e_*=\EE[F_{w_j}(\varnothing)\one_{E_j}\mid\mathcal F_j].
\]
Taking conditional expectations given $\mathcal F_j$ and subtracting
$m(I_j)$ gives
\[
 e_{J_j}-\bigl(m(I_j)-m(J_j)\bigr)-e_*
 \le M_j-\widehat M_{j-1}\le 2L+e_{I_j}.
\]
Since $m(I_j)\ge m(J_j)$ and $e_*\ge0$, the triangle inequality
now gives \eqref{eq:sketch-comparison-bound}.

We bound the terms on the right-hand side in turn.
Since $J_j=U^k(I_j)$, \eqref{eq:depth} and \eqref{eq:width} give
\[
 0\le m(I_j)-m(J_j)
 \le C_q\{k+\log(D+1)\}\le C_qL.
\]
By Jensen's inequality, H\"older's inequality,
\eqref{eq:tail}, and the bound on $\PP(E_j)$,
\[
 \|e_*\|_2\le\|F_{w_j}(\varnothing)\one_{E_j}\|_2
 \le\|F_{w_j}(\varnothing)\|_4\PP(E_j)^{1/4}
 \le C_qD(D+1)^{-1}\le C_q.
\]
Finally, both $I_j$ and $J_j$ are $\mathcal G_t$-measurable.
Since $\mathcal F_j=\mathcal G_t$ and $w_j-t=L$,
Lemma~\ref{lem:selection} and \eqref{eq:balance} give
\[
 \|e_B\|_2\le C_qD\bigl(D^de^{-\kappa_qL}+e^{-c_qD}\bigr)^{1/4}\le C_q,
 \qquad B\in\{I_j,J_j\}.
\]
Combining all the bounds above with \eqref{eq:sketch-projection} and
\eqref{eq:sketch-comparison-bound}, we obtain
\[
 \|M_j-M_{j-1}\|_2
 \le \|M_j-\widehat M_{j-1}\|_2 \le C_qL.
\]
\end{proof}

\subsection{Concentration of box passage times and cutoff}
\label{sec:rect-proof}

\begin{proof}[Proof of Theorem~\ref{thm:rect}]
We first prove \eqref{eq:rect-variance} for the finite-volume box passage time $T_R^\Lambda$.
Let $j_*=\lceil(\tau_q+1)D/L\rceil$, where $\tau_q$
is from \eqref{eq:tail}.
By \eqref{eq:passage-stopping-time},
$T_R^\Lambda\wedge j_*L$ is $\mathcal F_{j_*}$-measurable.
Since $M_{j_*}=\EE[T_R^\Lambda\mid\mathcal F_{j_*}]$
is the $L^2$ projection of $T_R^\Lambda$,
\[
\|T_R^\Lambda-M_{j_*}\|_2^2
\le \EE[(T_R^\Lambda-j_*L)_+^2]
\le C_qe^{-c_qD},
\]
where the last inequality follows from
\eqref{eq:tail} and $j_*L\ge(\tau_q+1)D$.

By orthogonality of martingale increments
and Lemma~\ref{lem:increment},
\[
\Var(T_R^\Lambda)
=\|T_R^\Lambda-M_{j_*}\|_2^2
 +\sum_{j=1}^{j_*}\|M_j-M_{j-1}\|_2^2
\le C_qe^{-c_qD}+C_qj_*L^2.
\]
By \eqref{eq:scales}, $L\le C_q\log(D+1)$, so
$j_*L^2\le(\tau_q+1)DL+L^2\le C_qD\log(D+1)$.
This proves \eqref{eq:rect-variance} uniformly in $\Lambda$.

We next extend the variance bound \eqref{eq:rect-variance} to the
full-lattice box passage time
$T_R^{\rm e}$ and establish the tail bound \eqref{eq:full-lattice-tail}.
Fix $R$ and let $\Lambda_\ell=[-\ell,\ell]^d\cap\mathbb Z^d$.
Couple the stationary processes $\sigma^{\Lambda_\ell}$ and
$\sigma^{\rm e}$ using the restrictions of a common product initial
configuration and a common collection of marked Poisson clocks on
$\mathbb Z^d$.

For $x\in\mathbb Z^d$ and an integer $k\ge0$, let
\[
 \mathcal C_k(x)=\{x-y:y\in\mathbb Z_{\ge0}^d,\ \|y\|_1\le k\}.
\]
If $\mathcal C_k(x)\subseteq\Lambda_\ell$, a disagreement at $x$ between
$\sigma^{\Lambda_\ell}$ and $\sigma^{\rm e}$ during $[0,v]$ requires
a backward sequence of at least $k+1$ rings along a directed path.
In particular, such a sequence contains $k+1$ rings in reverse chronological order along
a path of $k$ steps. As in the proof of Lemma~\ref{lem:advance}, there are at most $d^k$ such paths, and the expected
number of ordered ring tuples along each path is $v^{k+1}/(k+1)!$.
Consequently,
\begin{equation}\label{eq:lattice-disagreement}
 \PP\left(\sigma_x^{\Lambda_\ell}(u)\ne\sigma_x^{\rm e}(u)
                  \text{ for some }u\in[0,v]\right)
 \le\frac{d^k v^{k+1}}{(k+1)!}.
\end{equation}

For fixed $x$ and $v$, taking
$k=\lfloor\ell/2\rfloor$ makes the
right-hand side summable in $\ell$.
By the Borel--Cantelli lemma, almost surely, the spin paths
$\sigma_x^{\Lambda_\ell}$ and
$\sigma_x^{\rm e}$ agree on $[0,v]$
for all sufficiently large $\ell$.
Taking a countable intersection over $x\in\mathbb Z^d$ and positive
integers $v$, we obtain almost-sure eventual agreement at every
fixed site on every bounded time interval.

In particular, for every fixed $v>0$,
the legal rings in $R$ agree through time $v$
for all sufficiently large $\ell$, almost surely.
By \eqref{eq:rect-recursion},
\[
T_R^{\Lambda_\ell}\wedge v
=T_R^{\rm e}\wedge v
\]
eventually, almost surely.
Passing to the limit in \eqref{eq:tail}
gives \eqref{eq:full-lattice-tail}, and
in particular $T_R^{\rm e}<\infty$
almost surely. Hence
$T_R^{\Lambda_\ell}\to T_R^{\rm e}$
almost surely.

Moreover, \eqref{eq:tail} gives
\[
 \sup_{\ell:R\subseteq\Lambda_\ell}
 \EE[(T_R^{\Lambda_\ell})^4]\le C_qD^4.
\]
Thus the first two moments converge:
\begin{equation}\label{eq:rect-moment-limit}
 \lim_{\ell\to\infty}\EE[(T_R^{\Lambda_\ell})^i]
 =\EE[(T_R^{\rm e})^i],\qquad i=1,2.
\end{equation}
Taking the limit in \eqref{eq:rect-variance}
completes the proof.
\end{proof}

\begin{proof}[Proof of Theorem~\ref{thm:main}]
Take $R=\Lambda=\LambdaN$, so $D=dn$ and
$T_R^\Lambda=T_n$ by
\eqref{eq:square-passage-identification}.
Theorem~\ref{thm:rect} gives
\[
\Var(T_n)
\le C_qn\log(n+1).
\]

We next establish the linear bounds
\begin{equation}\label{eq:linear-mean-section}
c_qn\le\EE T_n\le C_qn.
\end{equation}
By \cite[Theorem~2.4]{Chleboun2026},
$t_{\mathrm{mix}}^{(n)}(1/2)\ge 2c_qn$
for some $c_q>0$ and all sufficiently large $n$.
Hence $d_n(c_qn)>1/2$, and
\eqref{eq:mixing-upper} gives
\[
 \EE T_n
 \ge c_qn\,\PP(T_n>c_qn)
 \ge c_qn/2.
\]
Adjusting the constant covers all $n\ge2$.
For the upper bound, \eqref{eq:tail} and
\eqref{eq:square-passage-identification} give
\[
 \PP(T_n>d\tau_qn+u)
 \le C_qe^{-c_qu},\qquad u\ge0,
\]
and thus $\EE T_n\le d\tau_qn+C_q$,
proving \eqref{eq:linear-mean-section}.

Finally, Corollary~\ref{cor:mixing-from-concentration}
and Cauchy--Schwarz yield
\[
|t_{\mathrm{mix}}^{(n)}(\varepsilon)-\EE T_n|
\le C_{q,\varepsilon}
\bigl(1+\sqrt{\Var(T_n)}\bigr)
\le C_{q,\varepsilon}
\sqrt{n\log(n+1)}.
\]
This proves \eqref{eq:main-mixing}. Since $\sqrt{n\log(n+1)}=o(n)$,
\eqref{eq:linear-mean-section} gives
$t_{\mathrm{mix}}^{(n)}(\varepsilon)/\EE T_n\to1$ for every
$\varepsilon\in(0,1)$, proving cutoff.
\end{proof}

\section{Passage times in the orthant}\label{sec:rectangles}
In the remainder of this paper, we prove our second main result,
Theorem~\ref{thm:shape}, concerning the limiting shape in the
positive orthant $\Lambda_\infty$.

In Section~\ref{sec:rectangles}, we establish a relationship
between $H_x^{\rm e}$ and box passage times analogous to
Proposition~\ref{prop:passage-coupling} in the finite-volume setting.
We then derive variance and tail bounds for box passage times.

Recall the processes $\eta^{{\rm e},\xi}$ introduced after
Definition~\ref{def:north-east} and the passage times $H_x^{\rm e}$
defined in Definition~\ref{def:quadrant}, as well as $\sigma^{\rm e}$ introduced in Definition~\ref{def:rect}.
The argument for the following proposition is very similar to the proof of Proposition~\ref{prop:passage-coupling}.

\begin{proposition}\label{prop:identification}
There is a same-noise coupling of all processes $\eta^{{\rm e},\xi}$ and a
stationary full-lattice North-East
process $\sigma^{\rm e}$, with shared initial
spins on $\Lambda_\infty^c$, such that, almost surely, for every $x\in \Lambda_\infty$,
\begin{align}
 H_x^{\rm e}
 &=\ell_x^{\sigma^{\rm e}}
       \bigl(\max_{y\in\mathcal N(x)}H_y^{\rm e}\bigr),
 \label{eq:Hrecursion}\\
 \eta_x^{{\rm e},\xi}(t)&=\sigma_x^{\rm e}(t),\qquad
 t\ge H_x^{\rm e},\quad \xi\in\{0,1\}^{\Lambda_\infty}.
 \label{eq:permanent}
\end{align}
Under this coupling,
\begin{equation}\label{eq:identification}
 H_x^{\rm e}
 =T_{[\vec{1},x]}^{\rm e}
 =B_{[\vec{1},x]}^{\sigma^{\rm e}}(0).
\end{equation}
\end{proposition}

\begin{proof}
For each
$\xi\in\{0,1\}^{\Lambda_\infty}$, let $\eta_x^{{\rm e},\xi}(0)=\sigma_x^{\rm e}(0)$ on $\Lambda_\infty^c$
and $\eta_x^{{\rm e},\xi}(0)=\xi_x$ on $\Lambda_\infty$. Couple all these processes using the same marked Poisson
processes $(\mathcal T_x,\beta_x)_{x\in\mathbb Z^d}$.
Since $\mathcal N(x)\subseteq\Lambda_\infty^c$ for every
$x\in\Lambda_\infty^c$, we have
\[
 \eta_x^{{\rm e},\xi}(t)=\sigma_x^{\rm e}(t),
 \qquad x\in\Lambda_\infty^c,\quad t\ge0,
 \quad \xi\in\{0,1\}^{\Lambda_\infty}.
\]

As in the proof of Proposition~\ref{prop:passage-coupling},
we prove \eqref{eq:Hrecursion} and \eqref{eq:permanent}
simultaneously by induction on $h(x)$.
For $x=\vec{1}$, since
$\mathcal N(x)\subseteq\Lambda_\infty^c$, we have
\[
 H_x^{\rm e}
 =\ell_x^{\eta^{{\rm e},\one}}(0)
 =\ell_x^{\sigma^{\rm e}}(0).
\]
If $H_x^{\rm e}=\infty$, both sides of
\eqref{eq:Hrecursion} are infinite.
Otherwise, if $H_x^{\rm e}<\infty$, then
\[
 \eta_x^{{\rm e},\xi}(H_x^{\rm e})
 =\sigma_x^{\rm e}(H_x^{\rm e})
 =\beta_x(H_x^{\rm e}),
 \qquad \xi\in\{0,1\}^{\Lambda_\infty}.
\]
The identical predecessor paths and marked Poisson processes
preserve this equality thereafter.

Now fix $x\in\Lambda_\infty\setminus\{\vec{1}\}$ and suppose
that both identities hold at its predecessors in
$\Lambda_\infty$. Set
\[
 \underline H_x^{\rm e}
 =\max_{y\in\mathcal N(x)}H_y^{\rm e}.
\]
There exists $y\in\mathcal N(x)\cap\Lambda_\infty$ such that
$H_y^{\rm e}=\underline H_x^{\rm e}$. By the definition of
$H_y^{\rm e}$,
\[
 \eta_y^{{\rm e},\one}(t)=1,
 \qquad 0\le t<\underline H_x^{\rm e}.
\]
Thus no ring at $x$ in $\eta^{{\rm e},\one}$ is legal before
$\underline H_x^{\rm e}$.
If $\underline H_x^{\rm e}=\infty$, then
$H_x^{\rm e}=\infty
=\ell_x^{\sigma^{\rm e}}(\underline H_x^{\rm e})$.
Otherwise, by the induction hypothesis and the coupling
on $\Lambda_\infty^c$, we have
\[
 \eta_y^{{\rm e},\xi}(t)=\sigma_y^{\rm e}(t),
 \qquad y\in\mathcal N(x),\quad
 t\ge\underline H_x^{\rm e},\quad
 \xi\in\{0,1\}^{\Lambda_\infty}.
\]
Since distinct Poisson clocks almost surely never ring
simultaneously, it follows that
\[
 H_x^{\rm e}
 =\ell_x^{\eta^{{\rm e},\one}}(\underline H_x^{\rm e})
 =\ell_x^{\sigma^{\rm e}}(\underline H_x^{\rm e}),
\]
proving \eqref{eq:Hrecursion}.
If $H_x^{\rm e}<\infty$, the same argument as in the base
case gives
\[
 \eta_x^{{\rm e},\xi}(t)=\sigma_x^{\rm e}(t),
 \qquad t\ge H_x^{\rm e},\quad
 \xi\in\{0,1\}^{\Lambda_\infty},
\]
proving \eqref{eq:permanent} and completing the induction.

The sites of $\Lambda_\infty$ that can reach $x$ along a directed path are exactly $R=[\vec{1},x]$.
By \eqref{eq:Hrecursion} and \eqref{eq:rect-recursion},
both $(H_y^{\rm e})_{y\in R}$ and $(t_y)_{y\in R}$
satisfy the same recursion on $R$ with $\sigma=\sigma^{\rm e}$ and zero predecessor times.
Hence
\[
 H_x^{\rm e} = t_x
 =B_R^{\sigma^{\rm e}}(0)
 =T_R^{\rm e},
\]
which proves \eqref{eq:identification}. This completes the proof.
\end{proof}

As in the finite-volume setting, the key advantage of working with $T_R^{\rm e}$ is that
it allows us to exploit the time-translation invariance of $\sigma^{\rm e}$. To this end, we introduce the following notation.

\begin{defnstar}[Time translation]
\phantomsection\label{def:time-translation}
For a North-East process $\rho$ and finite $u\ge0$, define $\theta_u\rho$
on the same active set by
\[
 (\theta_u\rho)_x(t)=\rho_x(u+t),\qquad t\ge0.
\]
For each active site $x$, define its driving randomness by
\[
 \mathcal T_x^{\theta_u\rho}
 =\{s-u:s\in\mathcal T_x^\rho,\ s>u\},\qquad
 \beta_x^{\theta_u\rho}(t)=\beta_x^\rho(u+t)
 \quad(t\in\mathcal T_x^{\theta_u\rho}).
\]
\end{defnstar}

For $u,v\ge0$, the pathwise identity
\[
 \ell_x^{\sigma^{\rm e}}(u+v)
 =u+\ell_x^{\theta_u\sigma^{\rm e}}(v)
\]
together with \eqref{eq:rect-recursion} gives
\begin{equation}\label{eq:Bshift}
 B_R^{\sigma^{\rm e}}(u)=u+B_R^{\theta_u\sigma^{\rm e}}(0).
\end{equation}
Recall that $b(x)=\EE H_x^{\rm e}$ for $x\in\Lambda_\infty$.
We now list several properties of the passage times $H_x^{\rm e}$:

\begin{corollary}
\label{cor:quadrant-passage-properties}
Almost surely,
\begin{equation}\label{eq:spatial-monotonicity}
 x\preceq y\quad\Longrightarrow\quad H_x^{\rm e}\le H_y^{\rm e}
 \qquad(x,y\in \Lambda_\infty).
\end{equation}
The function $b$ is nondecreasing in each coordinate and satisfies
\begin{equation}\label{eq:b-symmetry}
 b(x_1,\ldots,x_d)=b(x_{\rho(1)},\ldots,x_{\rho(d)})
\end{equation}
for every $x\in\Lambda_\infty$ and every permutation $\rho$ of $[d]$.
Let $\sigma^{\rm e}$ be a stationary full-lattice process.
For every $x=(x_1,\ldots,x_d)\in\Lambda_\infty$,
every box $R$ with side lengths $x_1,\ldots,x_d$, and
every $u\ge0$,
\begin{equation}\label{eq:mean-shift}
 \EE B_R^{\sigma^{\rm e}}(u)=u+b(x).
\end{equation}
\end{corollary}
\begin{proof}
Iterating \eqref{eq:Hrecursion} along a directed path proves
\eqref{eq:spatial-monotonicity}. Taking expectations shows that $b$ is nondecreasing in each coordinate. Since both the North-East dynamics and $\pi$ are invariant
under coordinate permutations, \eqref{eq:b-symmetry} follows. For fixed $u$, the law of
$\sigma^{\rm e}$ is invariant under spatial and time translations, so
\eqref{eq:Bshift} and \eqref{eq:identification} give \eqref{eq:mean-shift}.
\end{proof}

\begin{proposition}[Full-lattice estimates for boxes]\label{prop:full-input}
Let $q_c<q<1$, let $\sigma^{\rm e}$ be a stationary full-lattice process, and let $R$ be any box
with side lengths $x_1,\ldots,x_d$ and $D=\sum_{i=1}^d x_i$. There exist $C_{q},c_{q} > 0$ such that for every $u\ge0$,
\begin{align}
 \Var(B_R^{\sigma^{\rm e}}(u))&\le C_q\,\wscale(D)^2,\label{eq:full-var}\\
 \PP(B_R^{\sigma^{\rm e}}(u)-u>C_qD+t)&\le C_q e^{-c_q t},\qquad t\ge0.\label{eq:input-tail}
\end{align}
\end{proposition}
\begin{proof}
With $u=0$, the random variable $B_R^{\sigma^{\rm e}}(0)$ is $T_R^{\rm e}$ by
Definition~\ref{def:rect}. Inequality~\eqref{eq:rect-variance} for $T_R^{\rm e}$ gives \eqref{eq:full-var}, and Inequality \eqref{eq:full-lattice-tail} gives
\eqref{eq:input-tail}. For $u\ge0$, \eqref{eq:Bshift} and
stationarity give $\Law(B_R^{\sigma^{\rm e}}(u)-u)=\Law(B_R^{\sigma^{\rm e}}(0))$, proving
both assertions. 
\end{proof}

\begin{corollary}
For all $x\in\Lambda_\infty$,
\begin{equation}\label{eq:linear-b}
 \|x\|_1-d+1\le b(x)\le C_q\|x\|_1.
\end{equation}
\end{corollary}

\begin{proof}
Combining \eqref{eq:identification} and \eqref{eq:input-tail}
gives the upper bound in \eqref{eq:linear-b}.
For the lower bound, it suffices to prove
\begin{equation}\label{eq:mean-increments}
 b(x+e_i)\ge b(x)+1,\qquad x\in\Lambda_\infty,\quad i\in[d].
\end{equation}
The variable $H_x^{\rm e}$ is measurable with respect to
the initial spins and marked clocks at sites $y\preceq x$,
and is therefore independent of the clock at $x+e_i$.
By \eqref{eq:Hrecursion}, $H_{x+e_i}^{\rm e}$ is no earlier
than the first ring at $x+e_i$ after $H_x^{\rm e}$.
Conditional on $H_x^{\rm e}$, the waiting time to that ring
is exponential with mean one. Taking expectations proves
\eqref{eq:mean-increments}.

Since $H_{\vec{1}}^{\rm e}$ is at least the first ring time
at $\vec{1}$, we have $b(\vec{1})\ge1$.
Iterating \eqref{eq:mean-increments} from $\vec{1}$ gives
the lower bound in \eqref{eq:linear-b}.
\end{proof}

\section{Directional means}\label{sec:means}
This section proves convergence of the normalized mean passage times along rays.
Lemma~\ref{lem:weak-concat} establishes approximate superadditivity
of $b$ on $F_I$.
A nearly subadditive sequence theorem in \cite{FurediRuzsa2020} then gives
the limits along rays generated by $v\in\mathbb Z_{\ge0}^d\setminus\{0\}$
in Lemma~\ref{lem:ray-means}.
Finally, Proposition~\ref{prop:mean-shape} extends the convergence
to arbitrary directions $u\in[0,\infty)^d$ and derives
the basic properties of the limiting function.

Recall the sets $F_I$ and the rounding convention $\lfloor u\rfloor_1$ from
Section~\ref{sec:basic-definitions}. For $u\in F_I$, the box
$[\vec{1},\lfloor u\rfloor_1]$ has side length one in each direction outside $I$.

\begin{lemma}\label{lem:weak-concat}
Fix a nonempty $I\subseteq[d]$. Let $r,s$ be integer vectors in $F_I$ and put
$D=\|\lfloor r+s\rfloor_1\|_1$. Then
\begin{equation}\label{eq:weak-concat}
 b(\lfloor r+s\rfloor_1)\ge b(\lfloor r\rfloor_1)+b(\lfloor s\rfloor_1)-C_q\wscale(D).
\end{equation}
\end{lemma}

\begin{proof}
We first note a monotonicity property of the passage recursion
for boxes. For a box $R=[z,z']$ and a nonnegative
boundary vector $a=(a_y)_{y\in\partial_-R}$, let $t_x(a)$
be defined by \eqref{eq:rect-recursion} with
$\sigma=\sigma^{\rm e}$ and boundary times $t_y(a)=a_y$
on $\partial_-R$.
Since each map $\ell_x^{\sigma^{\rm e}}$ is nondecreasing,
induction on $h(x)$ gives, pathwise,
\begin{equation}\label{eq:boundary-time-monotonicity}
 a\le a'\quad\Longrightarrow\quad t_x(a)\le t_x(a'),
 \qquad x\in R,
\end{equation}
where inequalities between boundary vectors are understood
componentwise. In particular,
$B_R^{\sigma^{\rm e}}(u)=t_{z'}(u\mathbf{1})$
is nondecreasing in $u$.

Let $z=\lfloor r\rfloor_1$, $v=\lfloor r+s\rfloor_1$, $R=[\vec{1},v]$, and
$R'=[z+\sum_{i\in I}e_i,v]$.
Let $Z=t_z$ and $X=t_v$, where $(t_x)_{x\in R}$ is defined by
\eqref{eq:rect-recursion} with $\sigma=\sigma^{\rm e}$ and
$t_y=0$ on $\partial_-R$.
Thus, by \eqref{eq:identification}, $\EE Z=b(\lfloor r\rfloor_1)=:b_1$ and
$\EE X=b(\lfloor r+s\rfloor_1)$. See Figure~\ref{fig:weak-concat} for $d=2$.

For every $x\in R'$ and $i\in I$, we have $z\preceq x-e_i$.
Induction in \eqref{eq:rect-recursion} therefore gives
$t_{x-e_i}\ge t_z=Z$.
For $i\notin I$, we have $x-e_i\in\partial_-R$ and hence
$t_{x-e_i}=0$. Since $I$ is nonempty, for every $x\in R'$,
\[
 \max_{i\in[d]}t_{x-e_i}
 =\max_{i\in I}t_{x-e_i}
 \ge t_z=Z.
\]
First raise to $Z$ the boundary times of $R'$ associated with
coordinates outside $I$. The original passage times still satisfy
the modified recursion, since at every site the maximum of the
predecessor times in directions belonging to $I$ is already at
least $Z$. Uniqueness by induction in height therefore shows that
this change leaves the passage times in $R'$ unchanged.
Next lower to $Z$ the remaining boundary times, which are all at
least $Z$. By \eqref{eq:boundary-time-monotonicity}, this can only
decrease the upper-corner time. The resulting recursion has
constant boundary time $Z$, and hence
\begin{equation}\label{eq:weak-pathwise}
 X\ge B_{R'}^{\sigma^{\rm e}}(Z).
\end{equation}
To obtain \eqref{eq:weak-concat}, we next use
\eqref{eq:full-var} to compare $Z$ with a fixed time $u$, at which
\eqref{eq:mean-shift} gives
$\EE B_{R'}^{\sigma^{\rm e}}(u)=u+b(\lfloor s\rfloor_1)$.

\begin{figure}[htbp]
    \centering
    \includegraphics[width=0.6\textwidth]{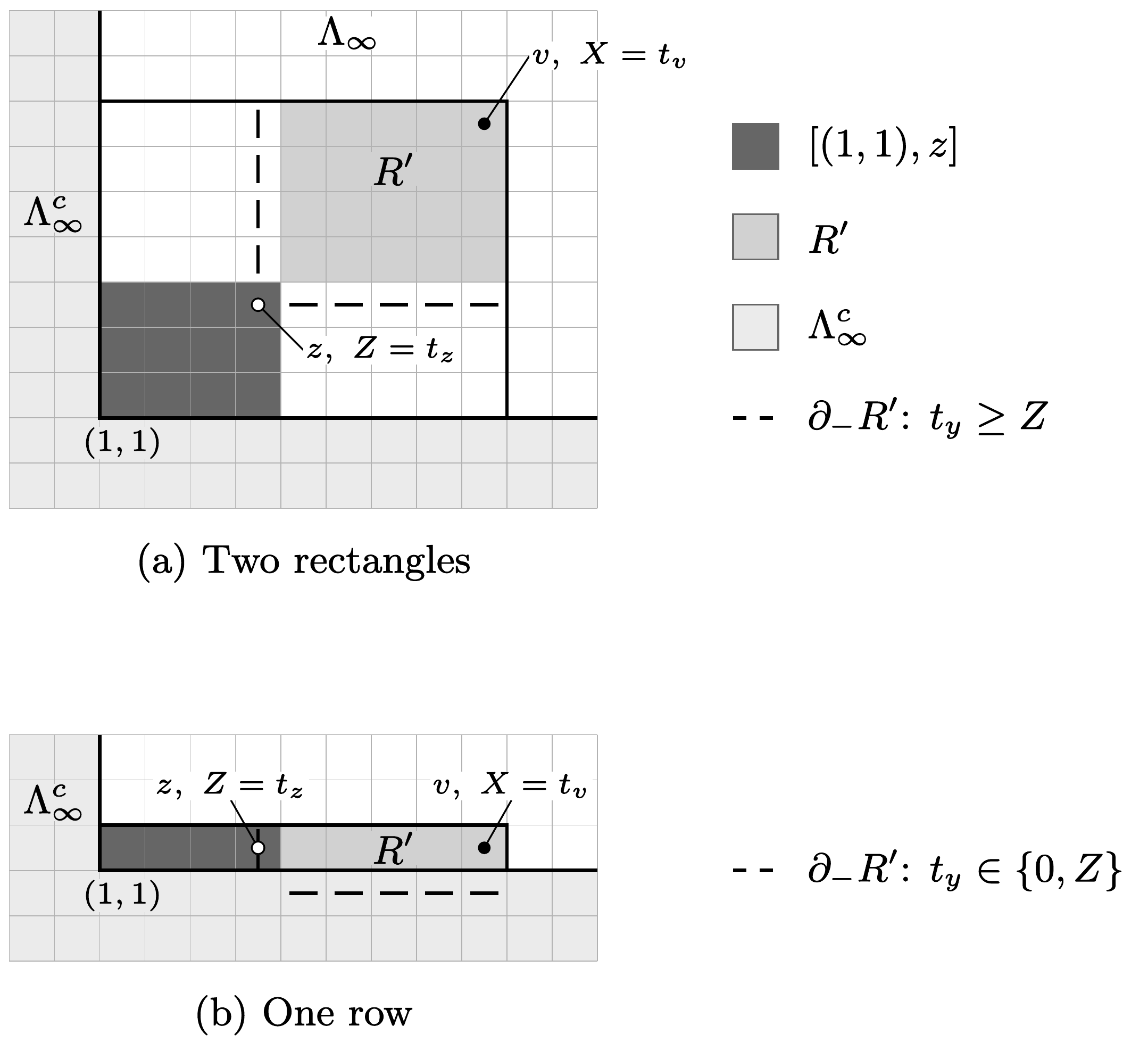}
\caption{Boundary-time comparison for $d=2$ in the proof of
Lemma~\ref{lem:weak-concat}. Panels (a) and (b) illustrate the cases
$I=\{1,2\}$ and $I=\{1\}$, respectively.
The dashed lines pass through the sites of $\partial_-R'$.
In both panels, the passage recursion for boxes is
driven by the stationary full-lattice process $\sigma^{\rm e}$.}
\label{fig:weak-concat}
\end{figure}

Let $b_2=b(\lfloor s\rfloor_1)$ and $\omega_D=C_q\wscale(D)$. By
\eqref{eq:full-var}, we may choose $C_q$ so that $\omega_D$ bounds
the standard deviations of $Z$, $X$, and
$B_{R'}^{\sigma^{\rm e}}(u)$ for every $u\ge0$.
Set $u_-=(b_1-3\omega_D)_+$. If $u_-=0$, then $Z\ge u_-$ surely;
otherwise Chebyshev's inequality gives $\PP(Z\ge u_-)\ge8/9$.
Using \eqref{eq:mean-shift}, \eqref{eq:full-var}, and Chebyshev's
inequality for the other two events shows that each of
\[
 Z\ge u_-,\qquad
 B_{R'}^{\sigma^{\rm e}}(u_-)\ge u_-+b_2-3\omega_D,
 \qquad X\le\EE X+3\omega_D
\]
has probability at least $8/9$. Their intersection therefore has
probability at least $2/3$. On that intersection, \eqref{eq:weak-pathwise} and
\eqref{eq:boundary-time-monotonicity} give
\begin{equation*}
 \EE X+3\omega_D
 \ge X
 \ge B_{R'}^{\sigma^{\rm e}}(Z)
 \ge B_{R'}^{\sigma^{\rm e}}(u_-)
 \ge b_1+b_2-6\omega_D.
\end{equation*}
Since the above chain of inequalities holds with positive
probability and its two outer quantities are deterministic,
we obtain $\EE X\ge b_1+b_2-9\omega_D$.
Absorbing the numerical factor into $C_q$ proves
\eqref{eq:weak-concat}.
\end{proof}

In the following lemma, we will need the following definition from \cite{FurediRuzsa2020}.

\begin{defn}\label{DefApproxSubadd}
Let $\mu>1$ and let $f:\mathbb N\to[0,\infty)$ be nondecreasing.
We call a real sequence $(a_n)_{n\ge1}$ $(\mu,1,f)$-subadditive if
\[
 a_{n+m}\le a_n+a_m+f(n+m)
 \qquad\text{whenever }1\le n\le m\le\mu n.
\]
\end{defn}

\begin{lemma}\label{lem:ray-means}
For every $v\in\mathbb Z_{\ge0}^d\setminus\{0\}$, the sequence $b(\lfloor nv\rfloor_1)/n$
has a finite limit. 
\end{lemma}
\begin{proof}
Fix $v\in\mathbb Z_{\ge0}^d\setminus\{0\}$ and put
$I=\{i\in[d]:v_i>0\}$. Let $c_n=b(\lfloor nv\rfloor_1)$ and
$f(k)=C_q\,\wscale(\|\lfloor kv\rfloor_1\|_1)=C_q\,\wscale(k\|v\|_1+d-|I|)$.
The function $f$ is nonnegative and increasing. For all positive
integers $n,m$, we have $nv,mv\in F_I$.
Thus \eqref{eq:weak-concat} gives
\[
 -c_{n+m}\le -c_n-c_m+f(n+m).
\]
Hence the sequence $(-c_n)$ is $(\mu,1,f)$-subadditive
for every $\mu>1$ in the sense of Definition \ref{DefApproxSubadd}. Moreover,
$\sum_{k\ge1} f(k)/k^2 <\infty$,
since its summand is
$O_{q,v}(k^{-3/2}\sqrt{\log(k+1)})$.
By \cite[Theorem~3]{FurediRuzsa2020},
$c_n/n$ converges, and \eqref{eq:linear-b}
ensures that the limit is finite.
\end{proof}

\begin{proposition}\label{prop:mean-shape}
For every $u\in[0,\infty)^d$, the limit
\begin{equation}\label{eq:gdef}
 g_q(u)=\lim_{n\to\infty}\frac{b(\lfloor nu\rfloor_1)}n
\end{equation}
exists. The function $g_q$ is coordinatewise nondecreasing,
concave and positively homogeneous of degree one, and satisfies
\eqref{eq:g_symmetry} and \eqref{eq:glinear}.
Its restriction to each $F_I$ is continuous.
Moreover, for every nonempty $I\subseteq[d]$ and every compact
$K\subset F_I$,
\begin{equation}\label{eq:mean-uniform-real}
 \sup_{u\in K}
 \left|t^{-1}b(\lfloor tu\rfloor_1)-g_q(u)\right|
 \longrightarrow0
 \qquad \text{as } t\to\infty,\ t\in\mathbb R.
\end{equation}
\end{proposition}

\begin{proof}
Since $\lfloor \vec{0}\rfloor_1=\vec{1}$, \eqref{eq:gdef} holds at the
origin with $g_q(\vec{0})=0$.
Fix a nonempty $I\subseteq[d]$ and write $F_I(\mathbb Q)$
and $F_I(\mathbb Z)$ for the rational and integer vectors
in $F_I$, respectively.
In the following argument all boxes and grids in $F_I$ refer
to the coordinates in $I$, with the other coordinates set to zero.

For $v\in F_I(\mathbb Z)$, Lemma~\ref{lem:ray-means} proves that
\[
 \gamma(v)=\lim_{n\to\infty}\frac{b(\lfloor nv\rfloor_1)}n
\]
exists. For $u\in F_I(\mathbb Q)$, let $m\in\mathbb N$ satisfy
$mu\in F_I(\mathbb Z)$, and let $v=mu$.
With $k_n=\lfloor n/m\rfloor$,
\[
 \lfloor k_nv\rfloor_1\preceq\lfloor nu\rfloor_1\preceq\lfloor (k_n+1)v\rfloor_1.
\]
Since $b$ is coordinatewise nondecreasing by
\eqref{eq:mean-increments} and $k_n/n\to1/m$,
the squeeze theorem yields
\[
 \lim_{n\to\infty}\frac{b(\lfloor nu\rfloor_1)}n
 =\frac{\gamma(v)}m=\frac{\gamma(mu)}m.
\]
The left-hand side depends only on $u$, so the right-hand
side is independent of the choice of $m$.
We use this common value to define $g_q$ on $F_I(\mathbb Q)$.
It follows directly from this definition that
\begin{equation}\label{eq:homogeneity_g}
 g_q(cu)=c\,g_q(u),\qquad
 c\in\mathbb Q_{>0},\quad u\in F_I(\mathbb Q).
\end{equation}
The coordinatewise monotonicity of $b$ carries over to
$g_q$ on $F_I(\mathbb Q)$.
Moreover, \eqref{eq:linear-b} yields \eqref{eq:glinear}
for every $u\in F_I(\mathbb Q)$.

We next extend $g_q$ by continuity within $F_I$.
Fix rational numbers $0<a<A$ and take
$u,v\in F_I(\mathbb Q)$ with
$a\le u_i,v_i\le A$ for $i\in I$.
Put $\delta=\|u-v\|_\infty$.
Since $u\preceq(1+\delta/a)v$, the coordinatewise
monotonicity of $g_q$ and \eqref{eq:homogeneity_g} give
\[
 g_q(u)\le g_q((1+\delta/a)v)
 =(1+\delta/a)g_q(v).
\]
Thus, by \eqref{eq:glinear},
\[
 g_q(u)-g_q(v)
 \le\frac{\delta}{a}\,g_q(v)
 \le\frac{dC_qA}{a}\,\delta.
\]
Interchanging $u$ and $v$ therefore gives
\begin{equation}\label{eq:g-local-lipschitz}
 |g_q(u)-g_q(v)|\le\frac{dC_qA}{a}\,\delta.
\end{equation}
Thus $g_q$ is uniformly continuous on every rational compact box in $F_I$. 
Since the rational vectors in $F_I$ are dense,
\eqref{eq:g-local-lipschitz} implies a unique continuous
extension of $g_q$ to $F_I$.
By continuity, \eqref{eq:homogeneity_g} extends to all positive real scalars and all vectors in $F_I$, respectively.

For $u\in F_I$ and $\delta>0$, there are rational vectors
$u^-,u^+\in F_I$ such that
\[
 u^-\preceq u\preceq u^+,
 \qquad
 \|u-u^-\|_\infty+\|u^+-u\|_\infty<\delta.
\]
Since $b$ is coordinatewise nondecreasing,
\[
 b(\lfloor nu^-\rfloor_1)\le b(\lfloor nu\rfloor_1)\le b(\lfloor nu^+\rfloor_1).
\]
Taking the lower and upper limits in this inequality gives
\[
 g_q(u^-)\le\liminf_{n\to\infty}\frac{b(\lfloor nu\rfloor_1)}n
 \le\limsup_{n\to\infty}\frac{b(\lfloor nu\rfloor_1)}n
 \le g_q(u^+).
\]
Continuity of $g_q$ on $F_I$, followed by
$\delta\downarrow0$, proves \eqref{eq:gdef}.

Since 
$[0,\infty)^d
=\{\vec0\}\cup
\bigcup_{\varnothing\ne I\subseteq[d]}F_I$, \eqref{eq:gdef} holds for every
$u\in[0,\infty)^d$.
The coordinatewise monotonicity
of $b$, together with \eqref{eq:b-symmetry} and \eqref{eq:linear-b}, now imply
the coordinatewise monotonicity of $g_q$,
\eqref{eq:g_symmetry} and \eqref{eq:glinear}
on $[0,\infty)^d$.
Since positive scaling preserves each $F_I$ and
$g_q(\vec{0})=0$, $g_q$ is positively homogeneous
of degree one on $[0,\infty)^d$.

We next prove that $g_q$ is superadditive on $[0,\infty)^d$.
First fix a nonempty $I\subseteq[d]$ and let
$u,v\in F_I(\mathbb Q)$.
Choose $m\in\mathbb N$ such that $mu,mv\in F_I(\mathbb Z)$.
Applying \eqref{eq:weak-concat} with $r=nmu$ and $s=nmv$
and dividing by $nm$, we obtain
\[
 \frac{b(\lfloor nm(u+v)\rfloor_1)}{nm}
 \ge \frac{b(\lfloor nmu\rfloor_1)}{nm}+\frac{b(\lfloor nmv\rfloor_1)}{nm}
 -\frac{C_q}{nm}\wscale\bigl(nm\|u+v\|_1+d-|I|\bigr).
\]
Since the last term tends to zero as $n\to\infty$,
\eqref{eq:gdef} gives
\begin{equation}\label{eq:gsuperadd}
 g_q(u+v)\ge g_q(u)+g_q(v).
\end{equation}
By continuity of $g_q$ on $F_I$, \eqref{eq:gsuperadd}
holds for all $u,v\in F_I$.

To extend \eqref{eq:gsuperadd} to $[0,\infty)^d$,
let $u,v\in[0,\infty)^d$ with $u+v\ne\vec{0}$
and put $I=\{i\in[d]:u_i+v_i>0\}$.
For every $\varepsilon>0$, both
$u+\varepsilon(u+v)$ and $v+\varepsilon(u+v)$
belong to $F_I$.
By positive homogeneity, superadditivity on $F_I$
and coordinatewise monotonicity,
\[
\begin{aligned}
 (1+2\varepsilon)g_q(u+v)
 &=g_q((1+2\varepsilon)(u+v))\\
 &\ge g_q(u+\varepsilon(u+v))
      +g_q(v+\varepsilon(u+v))\\
 &\ge g_q(u)+g_q(v).
\end{aligned}
\]
Letting $\varepsilon\downarrow0$ proves
\eqref{eq:gsuperadd} for all $u,v\in[0,\infty)^d$,
since the case $u+v=\vec{0}$ is immediate.
Positive homogeneity and superadditivity imply that
$g_q$ is concave on $[0,\infty)^d$.

Finally, fix a nonempty $I\subseteq[d]$, let $K$ be
a compact subset of $F_I$ and let $\varepsilon>0$.
Since $g_q$ is uniformly continuous on a compact box
with rational endpoints in $F_I$ containing $K$,
there is a finite rational grid on that box such that
each $u\in K$ lies between rational grid points
$v^-(u)\preceq u\preceq v^+(u)$ and
\[
 |g_q(v^-(u))-g_q(u)|
 +|g_q(v^+(u))-g_q(u)|<\varepsilon.
\]
For every $u\in K$,
\[
 b(\lfloor nv^-(u)\rfloor_1)\le b(\lfloor nu\rfloor_1)\le b(\lfloor nv^+(u)\rfloor_1).
\]
Convergence at the finitely many grid points, together
with the preceding bound, proves uniform convergence on $K$.

We now extend the uniform convergence from integer
to real scales.
For real $t\ge1$, let $n=\lfloor t\rfloor$ and set
$v=(t/n)u$. Since $1\le t/n\le2$, $v$ lies in the
compact set $\{au:u\in K,\ 1\le a\le2\}\subset F_I$.
Since $\lfloor nv\rfloor_1=\lfloor tu\rfloor_1$ and $(n/t)g_q(v)=g_q(u)$,
the integer-scale uniform convergence proves
\eqref{eq:mean-uniform-real}.
\end{proof}

In particular, by \eqref{eq:g_symmetry} and
\eqref{eq:glinear}, there is $\alpha_q\in[1,\infty)$
such that
\begin{equation}\label{eq:weak-edge-limit}
 g_q(e_i)=\lim_{n\to\infty}\frac{b(\lfloor ne_i\rfloor_1)}{n}
 =\alpha_q,\qquad i\in[d].
\end{equation}
By superadditivity and positive homogeneity of $g_q$,
together with \eqref{eq:weak-edge-limit}, we have
\begin{equation}\label{eq:edge-bound-interior}
 g_q(u)
 \ge\sum_{i=1}^d u_i g_q(e_i)
 =\alpha_q\|u\|_1
 \ge\alpha_q\|u\|_\infty.
\end{equation}

\section{Uniform passage limits and the shape}\label{sec:uniform}
In this section, we establish almost-sure counterparts of the mean passage-time limits on each $F_I$ and then invert these limits to obtain the limiting shape in the Hausdorff sense.

\begin{proposition}[Passage-time limits]\label{prop:uniform}
Almost surely, for every nonempty $I\subseteq[d]$ and compact $K\subset F_I$,
\begin{equation}\label{eq:uniform-interior-real}
 \sup_{u\in K}\left|t^{-1}H_{\lfloor tu\rfloor_1}^{\rm e}-g_q(u)\right|
 \longrightarrow0
 \qquad \text{as } t\to\infty,\ t\in\mathbb R.
\end{equation}
Moreover, for each $u\in[0,\infty)^d$,
\begin{equation}\label{eq:passage-L1}
 \EE\left|\frac{H_{\lfloor nu\rfloor_1}^{\rm e}}n-g_q(u)\right|
 \longrightarrow0.
\end{equation}
\end{proposition}
\begin{proof}
We first prove almost-sure convergence of $H_{x_n}^{\rm e}/n$ for the
countable collection of directions $v\in\mathbb Z_{\ge0}^d\setminus\{0\}$
and sequences $x_n=\lfloor nv\rfloor_1$.
We apply the Borel--Cantelli lemma at $n_j=j^3$ and then use spatial
monotonicity to fill in intermediate values of $n$. We then prove
uniform convergence on compact subsets of each $F_I$, extend to real
scales, and prove the $L^1$ limits.

Fix such a direction $v$.
Since $\|x_n\|_1\le n\|v\|_1+d$, \eqref{eq:identification},
\eqref{eq:full-var}, and Chebyshev's inequality give, for every $\delta>0$,
\[
 \PP\bigl(|H_{x_{n_j}}^{\rm e}-b(x_{n_j})|>\delta n_j\bigr)
 \le C_{q,v,\delta}\,j^{-3}\log(j+1).
\]
The right-hand side is summable.
For each sequence $x_n=\lfloor nv\rfloor_1$ and each positive rational
$\delta$, the Borel--Cantelli lemma gives, almost surely,
\[
 |H_{x_{n_j}}^{\rm e}-b(x_{n_j})|\le\delta n_j
\]
for all sufficiently large $j$. Let $\Omega_0$ be the intersection
of these probability-one events over all directions
$v\in\mathbb Z_{\ge0}^d\setminus\{0\}$ and all positive
rational $\delta$. On $\Omega_0$,
\[
 \frac{H_{x_{n_j}}^{\rm e}-b(x_{n_j})}{n_j}\longrightarrow0
\]
for every sequence $x_n=\lfloor nv\rfloor_1$.
By Lemma~\ref{lem:ray-means} and the definition of $g_q$,
$b(\lfloor nv\rfloor_1)/n\to g_q(v)$.
We now fill in intermediate values of $n$. If $n_j\le n\le n_{j+1}$, \eqref{eq:spatial-monotonicity} gives
\[
 \frac{H_{x_{n_j}}^{\rm e}}{n_{j+1}}
 \le\frac{H_{x_n}^{\rm e}}n
 \le\frac{H_{x_{n_{j+1}}}^{\rm e}}{n_j}.
\]
Taking lower and upper limits in the displayed inequalities and using
$n_{j+1}/n_j\to1$ gives
\begin{equation}\label{eq:integer-passage-limits}
 \frac{H_{\lfloor nv\rfloor_1}^{\rm e}}n\longrightarrow g_q(v),
 \qquad v\in\mathbb Z_{\ge0}^d\setminus\{0\}.
\end{equation}

Fix a nonempty $I\subseteq[d]$. We next extend from directions
$v\in F_I(\mathbb Z)$ to rational directions in $F_I(\mathbb Q)$.
Let $u=v/m$ with $v\in F_I(\mathbb Z)$ and $m\in\mathbb N$.
Since $\lfloor \lfloor n/m\rfloor v\rfloor_1\preceq\lfloor nu\rfloor_1\preceq\lfloor (\lfloor n/m\rfloor+1)v\rfloor_1$,
\eqref{eq:spatial-monotonicity} gives
\[
 H_{\lfloor \lfloor n/m\rfloor v\rfloor_1}^{\rm e}
 \le H_{\lfloor nu\rfloor_1}^{\rm e}
 \le H_{\lfloor (\lfloor n/m\rfloor+1)v\rfloor_1}^{\rm e}.
\]
After division by $n$, \eqref{eq:integer-passage-limits}
shows that both bounds converge to $g_q(v)/m=g_q(u)$,
where the equality follows from \eqref{eq:homogeneity_g}.
Thus, on $\Omega_0$,
\begin{equation}\label{eq:rational-passage-limits}
 \frac{H_{\lfloor nu\rfloor_1}^{\rm e}}n
 \longrightarrow g_q(u),
 \qquad u\in F_I(\mathbb Q).
\end{equation}

We now prove uniform convergence on compact subsets of $F_I$ for integer $n$. Let $K$ be a compact subset of $F_I$ and
let $\delta>0$. By the uniform continuity of $g_q$
on a compact box in $F_I$ with rational endpoints containing $K$, there exists
a finite rational grid $\mathcal S$ on this box
such that, for every $u\in K$, there are
$v^-(u),v^+(u)\in\mathcal S$ satisfying
\[
 v^-(u)\preceq u\preceq v^+(u),
 \qquad
  |g_q(v^\pm(u))-g_q(u)|\le\frac{\delta}{2}.
\]
Since $\mathcal S$ is finite, \eqref{eq:rational-passage-limits}
gives, for all sufficiently large $n$,
\[
 \max_{v\in\mathcal S}
 \left|\frac{H_{\lfloor nv\rfloor_1}^{\rm e}}{n}
 -g_q(v)\right|
 \le\frac{\delta}{2}.
\]
By \eqref{eq:spatial-monotonicity}, for every $u\in K$,
\[
 g_q(u)-\delta
 \le\frac{H_{\lfloor nv^-(u)\rfloor_1}^{\rm e}}{n}
 \le\frac{H_{\lfloor nu\rfloor_1}^{\rm e}}{n}
 \le\frac{H_{\lfloor nv^+(u)\rfloor_1}^{\rm e}}{n}
 \le g_q(u)+\delta.
\]
Consequently, for all sufficiently large $n$,
\[
 \sup_{u\in K}
 \left|\frac{H_{\lfloor nu\rfloor_1}^{\rm e}}{n}
 -g_q(u)\right|
 \le\delta,
\]
which proves
\begin{equation}\label{eq:uniform-interior}
\sup_{u\in K}\left|\frac{H_{\lfloor nu\rfloor_1}^{\rm e}}{n}-g_q(u)\right|\to 0 \qquad \text{as } n\to \infty.
\end{equation}

We now prove \eqref{eq:uniform-interior-real}, replacing the integer
$n$ in \eqref{eq:uniform-interior} by a real parameter $t$.
For $t\ge1$,
define $n=\lfloor t\rfloor$ and $v=(t/n)u$. Since $1\le t/n\le2$, the vectors
$v$ with $u\in K$ lie in a fixed compact box in $F_I$.
Since $\lfloor nv\rfloor_1=\lfloor tu\rfloor_1$ and
$(n/t)g_q(v)=g_q(u)$, \eqref{eq:uniform-interior}, applied on that box, gives \eqref{eq:uniform-interior-real}.

It remains to prove the $L^1$ limits. By \eqref{eq:identification},
\eqref{eq:full-var}, and the Cauchy--Schwarz inequality,
\begin{equation*}
 \frac1n\EE|H_{\lfloor nu\rfloor_1}^{\rm e}-b(\lfloor nu\rfloor_1)|
 =O_{q,u}\bigl(\sqrt{\log(n+1)/n}\bigr).
\end{equation*}
Combining this bound with
\eqref{eq:gdef} proves \eqref{eq:passage-L1}.

\end{proof}

For $i\in[d]$ and $t\ge0$, define
\[
 \lambda_i(t)=\sup\bigl(\{n\in\mathbb N:H_{\lfloor ne_i\rfloor_1}^{\rm e}\le t\}\cup\{0\}\bigr).
\]

\begin{corollary}\label{cor:edge-inversion}
Almost surely, for every $i\in[d]$, $\lambda_i(t)$ is finite for every $t\ge0$ and
\begin{equation}\label{eq:edge-inversion}
 \frac{\lambda_i(t)}t\longrightarrow\frac1{\alpha_q}
 \qquad\text{as }t\to\infty.
\end{equation}
Moreover, for every $t\ge0$,
\begin{equation}\label{eq:region-contained}
 \mathcal I_t\subseteq\{x\in\Lambda_\infty:x_i\le\lambda_i(t)\text{ for all }i\in[d]\}.
\end{equation}
\end{corollary}
\begin{proof}
On the probability-one event in Proposition~\ref{prop:uniform},
$H_{\lfloor ne_i\rfloor_1}^{\rm e}/n\to\alpha_q>0$, so $\lambda_i(t)$ is finite for every $t\ge0$.
For every $N\ge1$, $\lambda_i(t)\ge N$ once $t\ge H_{\lfloor Ne_i\rfloor_1}^{\rm e}$,
so $\lambda_i(t)\to\infty$ as $t\to\infty$.
For sufficiently large $t$, set $k=\lambda_i(t)$. By the definition
of $\lambda_i(t)$,
\[
 \frac{H_{\lfloor ke_i\rfloor_1}^{\rm e}}k\le\frac tk
 <\frac{k+1}k\frac{H_{\lfloor (k+1)e_i\rfloor_1}^{\rm e}}{k+1}.
\]
Since $k=\lambda_i(t)\to\infty$ as $t\to\infty$,
both outer terms converge to $\alpha_q$ by \eqref{eq:weak-edge-limit} and Proposition~\ref{prop:uniform}. Hence, $\lambda_i(t)/t\to1/\alpha_q$,
which completes the proof of \eqref{eq:edge-inversion}.
Finally, $\lfloor x_i e_i\rfloor_1\preceq x$ for every $x\in\Lambda_\infty$, so
\eqref{eq:region-contained} follows directly from the definition of $\lambda_i(t)$ and \eqref{eq:spatial-monotonicity}.
\end{proof}

We next verify that $\mathcal S_q$ is compact and has nonempty interior,
as asserted in Theorem~\ref{thm:shape}.
By definition, $\mathcal S_q$ is closed, and
\eqref{eq:edge-bound-interior} implies that
$\mathcal S_q\subseteq[0,\alpha_q^{-1}]^d$.
Hence, $\mathcal S_q$ is compact.
Moreover, the upper bound in \eqref{eq:glinear}
implies that
\[
\{u\in(0,\infty)^d:\|u\|_1<C_q^{-1}\}
\subseteq\mathcal S_q,
\]
so $\mathcal S_q$ has nonempty interior.

\begin{proposition}[Hausdorff convergence]\label{prop:Hshape}
Almost surely,
\[
 d_{\rm H}(t^{-1}\mathcal I_t,\mathcal S_q)\longrightarrow0
 \qquad\text{as }t\to\infty.
\]
\end{proposition}
\begin{proof}
Let $\Omega_1$ be the probability-one event on which the conclusions of
Proposition~\ref{prop:uniform}, Corollary~\ref{cor:edge-inversion},
and \eqref{eq:spatial-monotonicity} hold.
On $\Omega_1$, for all large $t$, $t^{-1}\mathcal I_t$ is nonempty
and, by \eqref{eq:edge-inversion}--\eqref{eq:region-contained}, lies
in one fixed compact box.

We first prove
\begin{equation}\label{eq:outer-Hausdorff-limit}
 \sup_{u\in t^{-1}\mathcal I_t}
 \inf_{w\in\mathcal S_q}\|u-w\|_\infty\to0
 \qquad\text{as }t\to\infty.
\end{equation}
If \eqref{eq:outer-Hausdorff-limit} failed, then there exist $\varepsilon>0$, a sequence $t_j\to\infty$,
and points $u_j\in t_j^{-1}\mathcal I_{t_j}$ such that
\begin{equation*}
 \inf_{w\in\mathcal S_q}\|u_j-w\|_\infty
 \ge\varepsilon
 \qquad\text{for all }j.
\end{equation*} 
We may pass to a
subsequence such that $u_j\to u$.
The above lower bound on the distance to $\mathcal S_q$ implies that $u\notin\mathcal S_q$,
since otherwise
\[
 \varepsilon
 \le\inf_{w\in\mathcal S_q}\|u_j-w\|_\infty
 \le\|u_j-u\|_\infty\to0.
\]

Since $\vec{0}\in\mathcal S_q$, we have \(u\ne\vec0\) and hence $u\in F_I$ for some nonempty $I$.
To apply
\eqref{eq:uniform-interior-real} on this $F_I$, fix $0<\delta<1$
and observe that, for all sufficiently large $j$,
\[
 \lfloor t_j(1-\delta)u\rfloor_1\preceq t_j u_j.
\]
Indeed, for $i\in I$ we have $(u_j)_i\ge(1-\delta)u_i$ eventually.
For $i\notin I$ the left-hand coordinate is one, while
$t_ju_j\in\Lambda_\infty$.
By \eqref{eq:spatial-monotonicity} and the choice of $u_j$,
$H_{\lfloor t_j(1-\delta)u\rfloor_1}^{\rm e}\le t_j$.
Dividing by $t_j$ and applying \eqref{eq:uniform-interior-real}
at $(1-\delta)u$ gives $(1-\delta)g_q(u)\le1$. Letting
$\delta\downarrow0$ yields $g_q(u)\le1$. By homogeneity,
$g_q((1-\delta)u)<1$ for every $0<\delta<1$, so
\eqref{eq:Sdef} gives $u\in\mathcal S_q$. This contradiction
proves \eqref{eq:outer-Hausdorff-limit}.

We next prove
\begin{equation}\label{eq:inner-Hausdorff-limit}
 \sup_{w\in\mathcal S_q}
 \inf_{u\in t^{-1}\mathcal I_t}\|u-w\|_\infty\to0
 \qquad\text{as }t\to\infty.
\end{equation}
Let
\[
 \mathcal D=
 \{w\in\mathbb Q_{\ge0}^d\setminus\{0\}:g_q(w)<1\}.
\]
By continuity of $g_q$ on each $F_I$, for every nonempty
$I\subseteq[d]$, the positive rational points in $F_I$ with
$g_q(u)<1$ are dense in
$\{u\in F_I:g_q(u)<1\}$.
The origin can be approximated along any coordinate axis,
since $g_q(e_i/n)\le C_q/n$ for every $i\in[d]$
by \eqref{eq:glinear}.
Thus $\mathcal D$ is dense in $\mathcal S_q$
by \eqref{eq:Sdef}.
For each $w\in\mathcal D$,
\eqref{eq:uniform-interior-real} gives
\[
 \frac{H_{\lfloor tw\rfloor_1}^{\rm e}}{t}
 \to g_q(w)<1.
\]
Consequently, $H_{\lfloor tw\rfloor_1}^{\rm e}<t$ for all
sufficiently large $t$, so $\lfloor tw\rfloor_1\in\mathcal I_t$.
Hence,
\[
 \inf_{u\in t^{-1}\mathcal I_t}\|u-w\|_\infty
 \le\|t^{-1}\lfloor tw\rfloor_1-w\|_\infty
 \le t^{-1}\to0.
\]
This establishes 
\begin{equation}\label{eq:pointwise-shape-approximation}
 \inf_{u\in t^{-1}\mathcal I_t}\|u-w\|_\infty\to0
 \qquad\text{as }t\to\infty,
 \qquad w\in\mathcal D.
\end{equation}

Given $\varepsilon>0$, by the compactness of $\mathcal S_q$
and the density of $\mathcal D$ in $\mathcal S_q$, there exists
a finite $\varepsilon$-net
$\mathcal D_\varepsilon\subset\mathcal D$ for $\mathcal S_q$,
i.e., a finite set satisfying
\[
 \sup_{w\in\mathcal S_q}
 \min_{z\in\mathcal D_\varepsilon}\|w-z\|_\infty
 \le\varepsilon.
\]
Moreover, \eqref{eq:pointwise-shape-approximation} implies that,
for all sufficiently large $t$,
\[
 \max_{z\in\mathcal D_\varepsilon}
 \inf_{u\in t^{-1}\mathcal I_t}\|u-z\|_\infty
 \le\varepsilon.
\]
For any $w\in\mathcal S_q$, choose
$z\in\mathcal D_\varepsilon$ such that
$\|w-z\|_\infty\le\varepsilon$.
By the triangle inequality,
\[
 \begin{aligned}
 \inf_{u\in t^{-1}\mathcal I_t}\|u-w\|_\infty
 &\le \|w-z\|_\infty
 +\inf_{u\in t^{-1}\mathcal I_t}\|u-z\|_\infty\le 2\varepsilon.
 \end{aligned}
\]
Since $\varepsilon>0$ is arbitrary, this establishes
\eqref{eq:inner-Hausdorff-limit} and completes the proof.
\end{proof}

\begin{lemma}\label{lem:zero}
For every $x\in \Lambda_\infty$ and $i\in[d]$,
\begin{equation}\label{eq:J-sandwich}
 H_x^{\rm e}\le J_x\le H_{x+e_i}^{\rm e}.
\end{equation}
Consequently, almost surely for all sufficiently large $t$,
\begin{equation}\label{eq:sets-distance}
 d_{\rm H}(\mathcal I_t,\mathcal R_t)\le1.
\end{equation}
\end{lemma}
\begin{proof}
Since the spin at $x$ can first become zero only at a legal ring,
$H_x^{\rm e}\le J_x$. At time $H_{x+e_i}^{\rm e}$, legality at $x+e_i$
requires the spin at $x$ to be zero immediately beforehand. Hence
$J_x\le H_{x+e_i}^{\rm e}$. This completes the proof of \eqref{eq:J-sandwich}.

We next prove \eqref{eq:sets-distance}.
The first inequality in \eqref{eq:J-sandwich} gives
$\mathcal R_t\subseteq\mathcal I_t$. If
$x\in\mathcal I_t\setminus\{\vec{1}\}$, there is an interior predecessor
$y=x-e_i\in \Lambda_\infty$. By \eqref{eq:J-sandwich},
$J_y\le H_x^{\rm e}\le t$, so $y\in\mathcal R_t$ and
$\|x-y\|_\infty=1$.
Finally, $J_{\vec{1}}\le H_{\vec{1}+e_1}^{\rm e}<\infty$ almost surely. For
every $t\ge J_{\vec{1}}$, the corner $\vec{1}$ also belongs to
$\mathcal R_t$. Combining these observations gives
\[
 \sup_{x\in\mathcal I_t}
 \inf_{y\in\mathcal R_t}\|x-y\|_\infty\le1,
 \qquad \text{for all sufficiently large $t$}.
\]
Since $\mathcal R_t\subseteq\mathcal I_t$, \eqref{eq:sets-distance} follows.
\end{proof}

\begin{proof}[Proof of Theorem~\ref{thm:shape}]
Proposition~\ref{prop:mean-shape} and Proposition~\ref{prop:uniform}
prove the passage-time assertions in Theorem~\ref{thm:shape}.
Proposition~\ref{prop:Hshape} gives the Hausdorff limit for $\mathcal I_t$.
By \eqref{eq:sets-distance} of Lemma~\ref{lem:zero} and the triangle inequality,
\[
 d_{\rm H}(t^{-1}\mathcal R_t,\mathcal S_q)
 \le t^{-1}+d_{\rm H}(t^{-1}\mathcal I_t,\mathcal S_q)
 \longrightarrow0
 \qquad\text{almost surely as }t\to\infty.
\]
This completes the proof of Theorem~\ref{thm:shape}.
\end{proof}

We conclude with a consequence for convergence to equilibrium behind
the front.
Under the same-noise coupling of the processes $\eta^{{\rm e},\xi}$ and
$\sigma^{\rm e}$ from Proposition~\ref{prop:identification}, the coupling
inequality gives, for every finite $\mathcal D\subset \Lambda_\infty$,
\begin{equation}\label{eq:TVcoupling}
 \sup_{\xi\in\{0,1\}^{\Lambda_\infty}}
 \left\|\Law\bigl((\eta_x^{{\rm e},\xi}(t))_{x\in \mathcal D}\bigr)
       -\operatorname{Ber}(p)^{\otimes \mathcal D}\right\|_{\TV}
 \le \PP\left(\max_{x\in \mathcal D}H_x^{\rm e}>t\right).
\end{equation}
On the event
$\{\max_{x\in\mathcal D}H_x^{\rm e}\le t\}$, equation
\eqref{eq:permanent} gives
$\eta_x^{{\rm e},\xi}(t)=\sigma_x^{\rm e}(t)$ for every $x\in\mathcal D$ and every
initial configuration $\xi$. The joint
law of $\sigma^{\rm e}(t)$ on $\mathcal D$ is product equilibrium. For
$\mathcal D=\varnothing$, both sides of \eqref{eq:TVcoupling} are understood
to be zero.

\begin{corollary}[Relaxation behind the shape]\label{cor:qual-relaxation}
For $q_c<q<1$ and a nonempty compact set $K\subset(0,\infty)^d$, define
$\mathcal D_t=tK\cap \Lambda_\infty$ for $t\ge0$. If
$\sup_{u\in K}g_q(u)<1$, then
\begin{equation}\label{eq:relaxation-main}
 \sup_{\xi\in\{0,1\}^{\Lambda_\infty}}
 \left\|\Law((\eta_x^{{\rm e},\xi}(t))_{x\in \mathcal D_t})-\operatorname{Ber}(p)^{\otimes \mathcal D_t}\right\|_{\TV}
 \longrightarrow 0\qquad(t\to\infty).
\end{equation}
If $\inf_{u\in K}g_q(u)>1$, almost surely no site of $\mathcal D_t$ has had a
legal ring in $\eta^{{\rm e},\one}$ by time $t$, for all sufficiently large $t$.
\end{corollary}
\begin{proof}
Let $\Omega_K$ be the probability-one event on which
\eqref{eq:uniform-interior-real} holds on $K$. On $\Omega_K$, if
$\sup_{u\in K}g_q(u)<1$, uniform convergence at the points $u=x/t\in K$
gives $H_x^{\rm e}<t$ for every $x\in\mathcal D_t$ and all sufficiently
large $t$.
Hence
$\one_{\{\max_{x\in \mathcal D_t}H_x^{\rm e}>t\}}\to0$ almost surely, and bounded
convergence gives
$\PP(\max_{x\in \mathcal D_t}H_x^{\rm e}>t)\to0$.
The bound \eqref{eq:TVcoupling} proves \eqref{eq:relaxation-main}.

If $\inf_{u\in K}g_q(u)>1$, \eqref{eq:uniform-interior-real} instead gives
$H_x^{\rm e}>t$ for every $x\in \mathcal D_t$ and all sufficiently large $t$.
\end{proof}

\appendix
\clearpage
\section{Notation and process conventions}\label{app:notation}
This appendix summarizes the main notation used throughout the paper.

\subsection{Processes and active sets}\label{app:notation-processes}
\begingroup
\small
\setlength{\LTleft}{0pt}
\setlength{\LTright}{\fill}
\renewcommand{\arraystretch}{1.05}
\begin{longtable}{@{}>{\raggedright\arraybackslash}p{0.22\textwidth}>{\raggedright\arraybackslash}p{0.55\textwidth}>{\raggedright\arraybackslash}p{\dimexpr0.23\textwidth-4\tabcolsep\relax}@{}}
\hline
\textbf{Symbol} & \textbf{Meaning and scope} & \textbf{Defined in}\\
\hline
\endfirsthead
\hline
\textbf{Symbol} & \textbf{Meaning and scope} & \textbf{Defined in}\\
\hline
\endhead
\hline
\endfoot
$q$, $p$, $q_c$ & Zero density $q$, one density $p=1-q$, and the infinite-volume ergodicity threshold. The open ergodic regime is $q_c<q<1$. & Section~\ref{sec:basic-definitions}\\[4pt]
$\LambdaN$, $\Omega_n$ & The cube $\{1,\ldots,n\}^d$ and its configuration space $\{0,1\}^{\LambdaN}$. & Section~\ref{sec:basic-definitions}\\[4pt]
$e_1,\ldots,e_d$, $\mathcal P$ & The standard coordinate vectors in $\mathbb Z^d$ and the set of these vectors. & Section~\ref{sec:basic-definitions}\\[4pt]
$\Lambda_\infty$, $\Lambda_\infty^c$ & The positive orthant $\{1,2,\ldots\}^d$ and its complement in $\mathbb Z^d$. & Section~\ref{sec:basic-definitions}\\[4pt]
$\Lambda$, $\omega$ & Active set and frozen exterior configuration on $\Lambda^c$, respectively. & Definition~\ref{def:north-east}\\[4pt]
$\mathcal N(x)$ & The predecessor set $\{x-e:e\in\mathcal P\}$. & Section~\ref{sec:basic-definitions}\\[4pt]
$\mathcal T_x^\eta$, $\beta_x^\eta(t)$ & Ring times and Bernoulli$(p)$ marks of the driving randomness of $\eta$ at $x$. & Definition~\ref{def:north-east}\\[4pt]
$\pi_\Lambda$, $\pi_n$, $\pi$ & Product Bernoulli$(p)$ laws on the active set $\Lambda$, on $\LambdaN$, and on $\mathbb Z^d$, respectively. & Section~\ref{sec:basic-definitions}\\[4pt]
$\eta^\xi$, $\eta^{\one}$ & Processes on $\LambdaN$ with frozen-zero exterior; initial configurations $\xi$ and all ones, respectively. & Section~\ref{sec:basic-definitions}\\[4pt]
$\sigma^\Lambda$ & Stationary North-East process on a finite box $\Lambda$, with frozen-zero exterior. & Definition~\ref{def:rect}\\[4pt]
$\eta^{{\rm e},\xi}$, $\eta^{{\rm e},\one}$ & Processes on $\mathbb Z^d$ started from $\xi$ or all ones on $\Lambda_\infty$, respectively, and independent Bernoulli$(p)$ spins on $\Lambda_\infty^c$. & Section~\ref{sec:basic-definitions}\\[4pt]
$\sigma^{\rm e}$ & Stationary North-East process on $\mathbb Z^d$. & Definition~\ref{def:rect}\\[4pt]
$\theta_u\rho$ & Time translation by $u$ of both the spin path and the marked clocks of a North-East process $\rho$. & Section~\ref{sec:rectangles}, \hyperref[def:time-translation]{Time translation}\\
\end{longtable}
\endgroup

\clearpage
\subsection{Passage times, regions, and limiting quantities}\label{app:notation-passage}
\begingroup
\small
\setlength{\LTleft}{0pt}
\setlength{\LTright}{\fill}
\renewcommand{\arraystretch}{1.05}
\begin{longtable}{@{}>{\raggedright\arraybackslash}p{0.22\textwidth}>{\raggedright\arraybackslash}p{0.55\textwidth}>{\raggedright\arraybackslash}p{\dimexpr0.23\textwidth-4\tabcolsep\relax}@{}}
\hline
\textbf{Symbol} & \textbf{Meaning and scope} & \textbf{Defined in}\\
\hline
\endfirsthead
\hline
\textbf{Symbol} & \textbf{Meaning and scope} & \textbf{Defined in}\\
\hline
\endhead
\hline
\endfoot
$x\preceq y$, $R$, $D$ & Coordinatewise order; a lattice box $R=[z,z']$; its side-length sum $D=\sum_i a_i$. & Section~\ref{sec:basic-conventions}; Definition~\ref{def:rect}\\[4pt]
$\partial_-R$, $t_x$ & The predecessor boundary outside $R$ and the recursively assigned passage times inside $R$. & Definition~\ref{def:rect}\\[4pt]
$\ell_x^\sigma(s)$ & First legal-ring time of $\sigma$ at $x$ strictly after $s$. & \eqref{eq:def-ell}\\[4pt]
$H_x$, $T_n$ & First legal-ring time at $x\in\LambdaN$ in $\eta^{\one}$, and the passage time to the upper corner $T_n=H_{(n,\ldots,n)}$. Set $H_x=0$ outside $\LambdaN$. & \eqref{eq:def-H} and following text\\[4pt]
$T_R^\Lambda$, $T_R^{\rm e}$ & Passage times to the upper corner from zero predecessor times, using $\sigma^{\Lambda}$ or $\sigma^{\rm e}$, respectively. & Definition~\ref{def:rect}\\[4pt]
$B_R^\sigma(u)$ & Passage time to the upper corner in the recursion for boxes driven by $\sigma$ with common predecessor time $u$. & Definition~\ref{def:rect}\\[4pt]
$H_x^{\rm e}$, $J_x$ & First legal-ring time and first-zero time at $x\in\Lambda_\infty$ in $\eta^{{\rm e},\one}$. Set $H_x^{\rm e}=0$ outside $\Lambda_\infty$. & Definition~\ref{def:quadrant}\\[4pt]
$b(x)$ & Mean passage time $\EE H_x^{\rm e}$. & Definition~\ref{def:quadrant}\\[4pt]
$d_n(t)$, $t_{\mathrm{mix}}^{(n)}(\varepsilon)$ & Worst-case total-variation distance to $\pi_n$ and its mixing time, for the finite cube with frozen-zero exterior. & Section~\ref{sec:basic-definitions}\\[4pt]
$\wscale(D)$ & Fluctuation scale $\sqrt{D\log(D+1)}$. & \eqref{eq:fluctuation-scale}\\[4pt]
$F_I$, $\lfloor u\rfloor_1$ & Vectors with positive coordinates precisely in $I$ and zeros elsewhere, and rounding down with each coordinate bounded below by one. & Section~\ref{sec:basic-definitions}\\[4pt]
$g_q$, $\alpha_q$ & $g_q(u)=\lim_{n\to\infty}b(\lfloor nu\rfloor_1)/n$ and $\alpha_q=g_q(e_i)$. & \eqref{eq:gdef}, \eqref{eq:weak-edge-limit}\\[4pt]
$\mathcal I_t$, $\mathcal R_t$ & Sublevel sets of $H_x^{\rm e}$ and $J_x$, respectively. & Definition~\ref{def:quadrant}\\[4pt]
$\mathcal S_q$, $d_{\rm H}$ & Deterministic limiting region and Hausdorff distance in the sup norm. & Section~\ref{sec:basic-definitions}\\[4pt]
$\lambda_i(t)$ & Largest index reached along coordinate edge $i$. & Before Corollary~\ref{cor:edge-inversion}\\[4pt]
$\mathcal D_t$ & Observation set $\mathcal D_t=tK\cap\Lambda_\infty$ for compact $K\subset(0,\infty)^d$. & Corollary~\ref{cor:qual-relaxation}\\
\end{longtable}
\endgroup

\clearpage
\subsection{Lower-set growth and the cutoff martingale}\label{app:notation-cutoff}
\begingroup
\small
\setlength{\LTleft}{0pt}
\setlength{\LTright}{\fill}
\renewcommand{\arraystretch}{1.05}
\begin{longtable}{@{}>{\raggedright\arraybackslash}p{0.22\textwidth}>{\raggedright\arraybackslash}p{0.55\textwidth}>{\raggedright\arraybackslash}p{\dimexpr0.23\textwidth-4\tabcolsep\relax}@{}}
\hline
\textbf{Symbol} & \textbf{Meaning and scope} & \textbf{Defined in}\\
\hline
\endfirsthead
\hline
\textbf{Symbol} & \textbf{Meaning and scope} & \textbf{Defined in}\\
\hline
\endhead
\hline
\endfoot
$G^A_{s,t}$, $G_t$ & Sites reached by time $t$, starting from a lower set $A$ at time $s$ and using legal rings of $\sigma^\Lambda$ in $R$. The shorthand is $G_t=G^\varnothing_{0,t}$. & Definition~\ref{def:growth}; \eqref{eq:reached-set-times}\\[4pt]
$F_s(A)$, $m(A)$ & Elapsed time from $s$ until the lower-set growth reaches $R$, and $m(A)=\EE F_0(A)$. & \eqref{eq:remaining}\\[4pt]
$U(A)$, $U^k(A)$, $\nu_A(x)$ & $U(A)=A\cup\{x\in R:\mathcal N(x)\cap R\subseteq A\}$, the $k$-fold iterate $U^k(A)$, and $\nu_A(x)=\inf\{k\ge0:x\in U^k(A)\}$ for $x\in R$. & \eqref{def:expand}; \eqref{eq:step-path-length} and preceding text\\[4pt]
$h(x)$, $d(A,B)$ & Height $\sum_i(x_i-1)$ and maximum directed-path length in $B\setminus A$, counted in sites. & Section~\ref{sec:basic-conventions}; Definition~\ref{def:path-difference}\\[4pt]
$\mathcal G_t$ & Sigma-field generated by the initial configuration and the marked clocks through time $t$: in $\LambdaN$ in the proof sketch and in $\Lambda$ for box passage times. & Sections~\ref{sec:sketch}, \ref{sec:conditional-mean}\\[4pt]
$\kappa_q$ & Exponential decay rate in the bound on the probability of no legal rings. & \eqref{eq:chronological}\\[4pt]
$\vartheta_q$, $L$ & Constant determining the time step $L=\lceil\vartheta_q\log(D+1)\rceil$ and the time step itself. & \eqref{eq:scales} and preceding text\\[4pt]
$\mathcal F_j$, $M_j$, $\widehat M_{j-1}$ & $\mathcal F_0$ is trivial and $\mathcal F_j=\mathcal G_{jL}$ for $j\ge1$; $M_j=\EE[T_R^\Lambda\mid\mathcal F_j]$ and $\widehat M_{j-1}=T_R^\Lambda\wedge s_j+m(I_j)$. & \eqref{eq:balance} and following text; \eqref{eq:increment-predictor}\\[4pt]
$s_j$, $w_j$ & Times $s_j=(j-1)L$ and $w_j=(j+1)L$ used in the increment bound. & Section~\ref{sec:one-increment}\\[4pt]
$I_j$, $J_j$, $E_j$ & Lower and upper approximations to $G_{w_j}$: $I_j=G_{s_j}$ and $J_j=U^k(I_j)$; exceptional event $E_j=\{G_{w_j}\not\subseteq J_j\}$. & \eqref{eq:increment-predictor} and preceding text\\
\end{longtable}
\endgroup
\clearpage

\section*{Acknowledgments}

The second author thanks NSERC for support through the Discovery Grants program (RGPIN-2022-03012).

This paper traces its origins to preliminary work by the second author ahead of a workshop at BIRS in 2022. He thanks Paul Chleboun and Ivailo Hartarsky for discussions of the cutoff problem at that workshop.

The initial draft of this paper grew out of a conversation between the second author and ChatGPT, in which he explored whether the arguments outlined in this preliminary work could be completed with its assistance. ChatGPT was able to complete several complicated estimates needed to obtain initial concentration results. However, the resulting arguments were considerably more involved than those presented in this paper, and it soon became clear that they encountered a fundamental barrier to establishing cutoff throughout the open ergodic regime and proving the full shape theorem.

The authors subsequently explored several approaches to overcoming this barrier, making extensive use of ChatGPT to assist with computations, estimates, and literature searches. For example, the use of the nearly subadditive sequence theorem of \citet{FurediRuzsa2020} was initially suggested by ChatGPT and was adopted after the authors recognized that it substantially simplified part of the proof of Theorem~\ref{thm:shape}. Some components of the paper, primarily the figure and the glossary in Appendix~\ref{app:notation}, were generated almost entirely by ChatGPT based on very rough descriptions, with only a small amount of direct human editing.
The authors take full responsibility for the mathematical arguments and the final content of the paper.

\bibliographystyle{plainnat}
\bibliography{ref}
\end{document}